\documentclass{article}

\usepackage[utf8]{inputenc}
\usepackage[T1]{fontenc}
\usepackage[english]{babel} 
\usepackage{fullpage}                
\usepackage{hyperref}                
\usepackage{enumitem}                
\usepackage[dvipsnames]{xcolor}      
\definecolor{myorange}{rgb}{0.86,0.58,0.06}
\definecolor{mygreen}{rgb}{0.192,0.64,0.05}
\usepackage{amsmath, amsthm, amssymb, mathtools,stmaryrd}
\usepackage{aliascnt}
\usepackage{mathrsfs}                
\usepackage{cancel}

\usepackage{graphicx}
\usepackage{epsfig}
\usepackage{subfigure}
\usepackage{pdfsync}
\usepackage{comment}
\usepackage[normalem]{ulem}
\usepackage{tikz}
\usetikzlibrary{arrows.meta, patterns}
\usepackage{cleveref}
\usetikzlibrary{calc, shapes.geometric}

\newaliascnt{teorema}{definizione}

\aliascntresetthe{teorema}

\newaliascnt{corollario}{definizione}

\aliascntresetthe{corollario}

\newaliascnt{proposizione}{definizione}

\aliascntresetthe{proposizione}

\newaliascnt{lemma}{definizione}
\newtheorem{lemma}[lemma]{Lemma}
\aliascntresetthe{lemma}

\newaliascnt{problema}{definizione}

\aliascntresetthe{problema}

\newaliascnt{esercizio}{definizione}

\aliascntresetthe{esercizio}

\newaliascnt{congettura}{definizione}

\aliascntresetthe{congettura}

\newaliascnt{theorem}{definizione}
\newtheorem{theorem}[theorem]{Theorem}
\aliascntresetthe{theorem}

\newaliascnt{definition}{definizione}
\newtheorem{definition}[definition]{Definition}
\aliascntresetthe{definition}

\newaliascnt{proposition}{definizione}
\newtheorem{proposition}[proposition]{Proposition}
\aliascntresetthe{proposition}

\newaliascnt{corollary}{definizione}
\newtheorem{corollary}[corollary]{Corollary}
\aliascntresetthe{corollary}

\newaliascnt{problem}{definizione}

\aliascntresetthe{problem}

\newaliascnt{assumption}{definizione}
\newtheorem{assumption}[assumption]{Assumption}
\aliascntresetthe{assumption}

\newaliascnt{conjecture}{definizione}

\aliascntresetthe{conjecture}

\newtheorem*{notation}{Notation}

\newtheoremstyle{myremark}
  {}   
  {}   
  {\normalfont} 
  {}
  {\bfseries}   
  {.}
  { }
  {}

\theoremstyle{myremark}

\newaliascnt{remark}{definizione}
\newtheorem{remark}[remark]{Remark}
\aliascntresetthe{remark}

\newaliascnt{example}{definizione}
\newtheorem{example}[example]{Example}
\aliascntresetthe{example}
\newtheorem*{example*}{Example} 
\newaliascnt{esempio}{definizione}

\aliascntresetthe{esempio}

\newaliascnt{osservazione}{definizione}

\aliascntresetthe{osservazione}

\newcommand{\N}{\mathbb{N}}
\newcommand{\Z}{\mathbb{Z}}

\newcommand{\R}{\mathbb{R}}

\newcommand{\Ocp}{\Pcal_{A,B,U,f}}

\newcommand{\s}{\mathbb{S}}

\DeclareMathOperator{\ext}{ext}

\DeclareMathOperator*{\argmax}{argmax}

\DeclareMathOperator{\dist}{dist}

\DeclareMathOperator{\interior}{int}
\DeclareMathOperator{\loc}{loc}

\DeclareMathOperator{\F}{G}

\DeclarePairedDelimiterX{\inp}[2]{\langle}{\rangle}{#1, #2}
\newcommand{\eps}{\varepsilon}

\def\Pcal{{\mathcal{P}}}

\newcommand{\stkout}[1]{\ifmmode\text{\sout{\ensuremath{#1}}}\else\sout{#1}\fi}

\def\Ncal{{\mathcal{N}}}
\def\UN{{\Ncal}}
\def\UNbar{{\overline{\UN}}}
\def\Ical{{\mathscr I}} 
\def\Scal{{\mathcal{S}}}
\title{A polar Zermelo navigation equation}

\title{A polar Zermelo navigation equation}

\author{%
  Matteo Della Rossa,\thanks{Dipartimento di Elettronica e Telecomunicazioni,
    Politecnico di Torino, corso Duca degli Abruzzi 24, 10129 Torino, Italy.
    Email: \texttt{matteo.dellarossa@polito.it}}%
  \and Lorenzo Freddi,\thanks{Dipartimento di Scienze Matematiche, Informatiche e Fisiche,
    Universit\`a di Udine, via delle Scienze 206, 33100 Udine, Italy.
    Email: \texttt{lorenzo.freddi@uniud.it},
    \texttt{mattia.pinatto@uniud.it}}%
  \and Lev V.\ Lokutsievskiy\thanks{Steklov Mathematical Institute of Russian Academy of Sciences,
    Ulitsa Gubkina  8, 119991 Moscow, Russia. 
    Email: \texttt{lion.lokut@gmail.com}}%
  \and Mattia Pinatto\footnotemark[2]%
}

\date{}   

\begin{document}

\maketitle

\begin{abstract}
We study a generalized version of Zermelo's navigation problem in the plane, i.e., a minimal-time problem in which the vessel's set of admissible velocities relative to the medium is an arbitrary convex body $U$ containing the origin in its interior, and is further subject to time- and position-dependent invertible linear transformations. This setting is motivated by sailing, where $U$ is the
velocity diagram of the boat and changes in the wind can rotate, expand or
contract it. Using the framework of convex trigonometry, we derive a
\emph{polar} navigation equation: a first-order ODE in normal form for an
angle parametrizing the boundary of the polar set $U^\circ$, which closely
mirrors Zermelo's classical equation. Unlike its non-parametric counterpart,
this equation requires no regularity of $\partial U$ and holds on the whole
time horizon, including singular arcs. We also provide first- and
higher-order necessary conditions for singular regimes, discuss integrable
autonomous cases, and show how a well-known tactical rule of yacht racing
for persistent wind shifts is recovered.
\end{abstract}

\


\medskip


\section{Introduction}

{
In 1931 Ernst Zermelo \cite{ZermeloII} formulated what is now known as the {\em navigation problem}: a vessel moves with constant speed $R$ relative to a surrounding medium, such as water, which is itself in motion with a given velocity field $f_0$, possibly depending on position and time. The task is to determine the steering strategy that takes the vessel from a prescribed initial point to a prescribed target in minimal time. 

The Zermelo navigation problem and its variants have been extensively studied in the literature, starting with Zermelo himself and followed by other eminent mathematicians, including Levi-Civita \cite{LC1931}, von Mises \cite{vM1931}, Mani\`a \cite{Mania1937} and Carath\'eodory \cite{Carath1967}. A comprehensive account of more recent contributions can be found in \cite{MPRR2025}; here we only mention \cite{Serres2009,K2019,BCW2023} for navigation on manifolds.

In Zermelo's original formulation, the set of admissible velocities of the vessel relative to the medium, i.e.,\ the set of admissible controls, is a ball, $\overline{\mathbb{B}_R(0)}$, of radius $R$ centered at the origin; equivalently, one may take its boundary sphere, since time-optimal trajectories are obtained by moving at full speed. The dynamics thus reads
\[
\dot x = f_0(t,x) + u, \qquad u \in U,
\]
with $U = \overline{\mathbb{B}_R(0)}\subset \R^2$, where the vector field $f_0:\R_+\times \R^2\to \R^2$ describes the current and, to a first approximation, the drift induced by waves. In a recent work \cite{DRFP2027} we have studied the more general situation in which $U$ is an arbitrary convex body, and, under suitable additional assumptions, even a non-convex set.

In the present paper we further allow the control set to undergo linear
transformations, that is, we consider the state equation
\[
\dot x = f_0(t,x) + F(t,x)\,u, \qquad u \in U,
\]
where $F(t,x)$ is an invertible $2\times 2$ matrix depending on time and position. In the navigation setting, $F$ models the effect of the wind. This is particularly natural in sailing, where $U$ is the \emph{velocity diagram}\footnote{In the sailing literature this set is usually called the \emph{polar diagram} (or \emph{polar plot}) of the boat, since it is represented in polar coordinates by giving the boat speed as a function of the angle between the heading and the true wind direction, for a fixed wind speed. We avoid this terminology to prevent confusion with the polar set $U^\circ$, which plays a central role in the sequel.} of the boat, i.e.\ the set of velocities it can attain for a given wind: a change in the wind direction rotates the diagram, while an increase or decrease of the wind speed expands or contracts it. Both effects are captured by taking $F(t,x)$ to be an invertible linear map. 

In \cite{DRFP2027} our main goal was to derive a navigation equation in
non-parametric form. Here we take a different point of view and work with
a parametrization of the boundary which arises naturally within the
framework of \emph{convex trigonometry} \cite{Lokut2019,ALS2021}. Assuming that $U$
contains the origin in its interior and associating to $U$ its
\emph{polar set}
\[
U^\circ := \{\, p \in \mathbb{R}^2 \;:\; \langle p, u \rangle \le 1
\ \text{for all } u \in U \,\},
\]
this theory defines generalized sine and cosine functions relative to the pair
$U$, $U^\circ$, which play the role of the classical trigonometric
functions when the Euclidean disc is replaced by an arbitrary convex body.
Besides providing an explicit parametrization of the control set, this framework conveniently describes the correspondence between boundary points of $U$ and of $U^\circ$ induced by convex duality. This description has already been successfully exploited in the analysis of optimal control problems with $2$-dimensional controls (see the examples in~\cite{Lokut2019,ALS2021}). {In the present manuscript  this parametrization leads to a \emph{polar} navigation
equation, in a form that closely mirrors Zermelo's classical one: a first-order
differential equation in normal form
\[
\dot\theta^\circ = \mathcal{Z}\bigl(t,x,\theta^\circ\bigr)
\qquad 
\]
whose unknown is an angle $\theta^\circ$ parameterizing $\partial U^\circ$. The map $\mathcal{Z}$  is given explicitly in \Cref{th:PZNE}.
Here, we emphasize that it depends only on the data of the problem,
namely the drift $f_0$, the matrix $F$, and their first-order
derivatives, evaluated along a trajectory,
as well as on the generalized trigonometric functions associated
with $U^\circ$. The use of the polar set is natural in this context:
the adjoint state in the Pontryagin Maximum Principle (PMP) lives
in the dual space, and the optimal control can be recovered from
$\theta^\circ$ via the convex duality correspondence between
$\partial U^\circ$ and $\partial U$.}

Compared with the non-parametric navigation equation derived
in~\cite{DRFP2027} and its generalization presented here,
the polar navigation equation offers several advantages.
In particular, it requires no regularity assumptions on the
boundary of $U$, unlike its non-parametric counterpart.
Moreover, it is valid over the entire time horizon, without
the need to distinguish between regular and singular regimes:
along singular arcs, it simply reduces to
\[
\dot\theta^\circ=0.
\]
These features suggest that the polar formulation may be
particularly well suited to numerical investigations.
Nevertheless, we also provide necessary conditions for the occurrence of singular regimes, since such regimes may give rise to peculiar phenomena, such as chattering, which deserve a separate analysis. Ruling out singular regimes is relevant also in connection with non-convex control sets. Indeed it is a nearly sufficient  condition (see \Cref{rem:sing}) 
for the corresponding optimal control to take values a.e.\
in the set of extreme points of $U$.  Whenever this is the
case, if the control is optimal for the problem with control set $U$, it remains optimal when $U$ is replaced by any compact, possibly non-convex, set $V$ whose convex hull is $U$. 
{In the autonomous case, i.e., when all the vector fields are
time-independent, further differentiation of the switching function
arising from the PMP, combined with a suitable version of the
Legendre-Clebsch inequality, yields higher-order necessary
conditions for the occurrence of singular regimes.
These criteria complement those available in the literature and,
in particular, provide additional means of ruling out 
singular regimes.
Their derivation is inspired by the classical theory of higher-order
necessary conditions for singular regimes; for an overview,
see~\cite{Kren77}, \cite[Section 2.8]{SLbook},
and~\cite[Chapter 20]{AgrSac04}.}

\

The paper is organized as follows. In \Cref{sec:PZNE} we formulate the
problem and state the standing assumptions, derive the necessary
optimality conditions provided by the Pontryagin Maximum Principle, and
obtain the polar version of Zermelo's navigation equation by means of
convex trigonometry.
A short subsection is devoted to deriving a non-parametric form of the
navigation equation for the present problem and to clarifying its
relation with the polar one. \Cref{subsec:SingularGeneral} is devoted to introducing regular and
singular regimes and to stating necessary conditions for the latter. \Cref{sec:sailing_example} specializes the polar navigation equation to
sailing and presents an explicit example in which we recover a
well-known tactical rule of yacht racing for the case of a persistent wind shift, i.e.\ a wind rotating continuously in one direction.  The last two sections deal with some specific features of the
autonomous case. In  \Cref{sec:higher_order_singular} we derive higher-order necessary
conditions for singular regimes, which are then discussed by means of
suitable examples. Beyond the study of singular regimes, the autonomous setting also allows for an explicit integration of the equations in some special cases: accordingly, \Cref{sec:auto_integrables} is devoted to presenting some integrable cases and examples.  Some definitions and results from planar convex duality used
throughout the paper are collected in \Cref{app:convex_analysis}.
} 

\

\textbf{Notation:} Let $\mathbb{R}_+:=[0,\infty)$ denote the set of nonnegative real numbers. In matrix expressions, all vectors are regarded as column vectors. In such expressions, given $v\in\mathbb{R}^n$, the transposed $v^\top$ denotes the corresponding row vector. We denote by $\inp{\cdot\,}{\cdot}:\R^n\times\R^n\to\R$ the Euclidean scalar product on $\mathbb{R}^n$, and, when convenient, we use the identity $\inp{x}{y}=x^\top y$, which holds in the adopted column-vector convention.  $R(\beta):=\left(\begin{smallmatrix}
     \cos\beta&-\sin\beta\\
\sin\beta&\cos\beta
\end{smallmatrix}\right)$denotes the counterclockwise rotation by angle $\beta$.   
Throughout the paper, all derivatives are understood in the distributional sense;
 for $W^{1,1}$ functions considered below, they agree a.e. with the classical derivatives (of the absolutely continuous representative).

\section{The polar Zermelo navigation equation}\label{sec:PZNE}
 Consider compact sets $A,B\subset \R^2$, three vector fields   $f_i:\R_+\times \R^2\to \R^2$, $i\in \{0,1,2\}$, and  the admissible set $\mathcal{A}$ of all pairs $(x, u) \in  W^{1,1}_{\loc}(\R_+, \R^2)\times L^0(\R_+, U)$ such that 
\begin{equation}\label{eq:StateEquation}
    \begin{cases}
         \dot{x}=f_0(t,x)+f_1(t,x)u_1+f_2(t,x)u_2\\
         x(0)\in A\\
         x(t_f)\in B
    \end{cases}
\end{equation}
for some $t_f\in \R_+$,
where the set  $U\subset\R^2$ is convex, compact, and satisfies  $0\in\interior U$. We will consider the problem
\begin{equation}
\label{Eq:Problem}
    \min_{(x,u)\in \mathcal{A}}t_f.
\end{equation}
A pair $(x,u)\in\mathcal{A}$, with associated final time $t_f$ (i.e., $x(t_f)\in B$ as in~\eqref{eq:StateEquation}), is said to be a \emph{time-optimal pair for problem~$\Ocp$} if $t_f\le \tilde t_f$ for every $(\tilde x,\tilde u)\in\mathcal{A}$ with associated final time $\tilde t_f$.
In the sequel, the optimal control problem of minimum time \eqref{Eq:Problem} will also be referred to as the problem $\Pcal_{A,B,U,f}$ with $f:=(f_0,f_1,f_2)$, or simply by $\Pcal_U$ when the sets $A$, $B$, and the fields $f_i$, are clear from the context.

Let us now state the standing assumptions on the functions
$f_i$ that define the dynamics in problem~$\Ocp$.
Since $f_0$ represents the component of the dynamics that is independent
of the control input $u$, it is commonly referred to as 
\emph{drift} or, in the present navigation setting, as 
\emph{current flow}. In contrast, $f_1$ and $f_2$ represent the
components of the dynamics that depend directly on the control variables.
Consequently, we state slightly different  assumptions on the drift $f_0$ and the control-dependent
terms $f_1$ and $f_2$ by requiring the latter to be a little bit more regular.

In what follows, given a function $g:\R_+\times \R^2\to \R^2$, the notation $\nabla_x g(t,x)$, or simply $\nabla_x g$, denotes the Jacobian matrix with respect to the spatial variable $x$, evaluated at $(t,x)$, whenever it exists.

\begin{assumption}[Hypotheses on the fields $f_i$]\label{Assump:BasicVectorFields}
    The map $f_0:\R_+\times \R^2\to \R^2$ satisfies the following conditions:
    \begin{enumerate}
\item the map $t\mapsto f_0(t,x)$ is Lebesgue measurable for all $x\in \R^2$;  
\item the map $x\mapsto f_0(t,x)$ is $C^1(\R^2,\R^2)$  for almost all $t\in\R_+$ and, moreover, for all compact $K\subset \R^2$ there exists $L_K\in L^1_{\rm loc}(\R_+)$ such that 
\[
\sup_{z\in K} |\nabla_x f_0(t,z)|\leq L_K(t)\;\;\;\text{for a.e.} \,t\in\R_+;
\]
\item for all compact $K\subset \R^2$ there exists  $m_K\in L^1_{\rm loc}(\R_+)$ such that 
\[
 \sup_{z\in  K}|f_0(t,z)|\leq m_K(t)\;\;\;\text{for a.e.} \,t\in\R_+.
\]

\end{enumerate}
{For $i=1,2$ we assume that 
\begin{enumerate}
\setcounter{enumi}{3}
    \item 
$f_i\in C^1(\R_+\times\R^2,\R^2)$; 
\item setting $F:=(f_1,f_2)$, we also assume that 
\begin{equation}
\tag{F} \label{assF}\det F(t,x)\ne0
\end{equation}
 for every $t\in \R_+$ 
 and every $x\in\R^2$. 
\end{enumerate}}
\end{assumption}
\noindent Throughout the rest of the paper, Assumption~\ref{Assump:BasicVectorFields} is understood to hold, even when not explicitly mentioned.

\begin{remark}[Interpretation of $F$]
    \label{rem:FU}
While the regularity assumptions above are fairly standard  and imply that every solution of the state equation belongs to $W^{1,1}_{\rm loc}$ (see for example~\cite[Chapter 1]{Hale_ODE}) condition~\eqref{assF} admits the following interpretation. Since the matrix $F(t,x)\in\mathbb{R}^{2\times 2}$ is invertible for all $(t,x)$, the transformed velocity set
\[
U_F(t,x):=\{F(t,x)u : u\in U\}
\]
is again a convex compact subset of $\mathbb{R}^2$ containing the origin in its interior. Indeed, $F(t,x)$ is a linear homeomorphism of $\mathbb{R}^2$, and therefore preserves convexity, compactness and interior points, while mapping the origin to itself.

 In sailing navigation applications, $U$ represents the set of admissible velocities corresponding to a reference wind direction and speed, while $U_F$ describes how this set is transformed as these wind conditions vary.
\end{remark}

\noindent The \emph{Hamiltonian} associated to $\Pcal_{A,B,U,f}$ is the function $H:\R_+\times \R^2\times \R^2\times \R^2\to \R$ defined by 
\begin{equation*}
    H(t, x,u,p):=\langle p,f_0(t,x)+f_1(t,x)u_1+f_2(t,x)u_2\rangle.
\end{equation*}

\begin{lemma}[PMP]\label{lem:PMP} Under \Cref{Assump:BasicVectorFields},
given a time-optimal pair $(x,u)$ for $\Pcal_{A,B,U,f}$, there exists  $p\in W^{1,1}((0,t_f),\R^2)$ such that\footnote{As usual, we identify every $p\in W^{1,1}((0,t_f),\mathbb{R}^2)$ with its continuous representative on $[0,t_f]$, so that $p(0)$ and $p(t_f)$ are well defined.}
\begin{enumerate}
        \item \emph{(nondegeneracy)} $p(t)\ne0$ for every $t\in[0,t_f]$;
        \item \emph{(adjoint equation and transversality conditions)} the adjoint state $p$ satisfies 
            \begin{equation} 
    \label{eq:AdjointEquation}
 \begin{cases}
               \dot{p}=
               - \big(\nabla_x f_0 +u_1\nabla_x f_1+u_2 \nabla_x f_2 \big)^\top p \quad \mbox{ in \ }(0,t_f),\\[1ex]
                p(0)\in  N_A(x(0)),\quad p(t_f)\in -N_B(x(t_f)),
            \end{cases}
    \end{equation}
         where $N_A$ and $N_B$ denote the (Clarke) normal cones to $A$ and $B$ respectively;
        \label{Item:AdjointEquation}
        \item\label{eq_wc} \emph{(maximum  condition)} 
        setting $h_1:=\langle p,f_1\rangle$, $h_2:=\langle p,f_2\rangle$, and $h:=(h_1,h_2)^\top$,  
        the control $u$ satisfies 
\begin{equation}\label{eq:Weierstrass}
            u(t)\in \argmax_{u\in U}\,\inp{h(t)}{u}\quad \text{ for a.a. }\  t\in (0,t_f);
        \end{equation}
        \item \label{Pt:evolution_H} 
        {\emph{(conservation of the Hamiltonian)}} 

      if $f_i$ is independent of time for all $i\in \{0,1,2\}$, then  there exists a constant $p_0\geq 0$ such that 
      \begin{equation}\label{eq:CONSTANCYHAMILTONIAN}
             H(x(t),u(t),p(t))= \inp{p(t)}{f_0(x(t))+f_1(x(t))u_1(t)+f_2(x(t))u_2(t)}=p_0
      \end{equation}
      for a.a.   $t\in (0,t_f)$. 
     \end{enumerate}
\end{lemma}

\begin{proof} For the proof, the reader is referred to \cite[Chapter 6]{Vinter2010Book}.
The only nonstandard aspect of the statement is the nondegeneracy condition, which can be established by considering a suitable augmented system, as in \cite[Lemma 4.1]{DRFP2027}.
\end{proof}

Any triple $(x,p,u):[0,t_f]\to \R^2\times \R^2\times \R^2$ satisfying the conditions {\em1.-3.}  of Lemma~\ref{lem:PMP} jointly with the state equation~\eqref{eq:StateEquation} is called a \emph{Pontryagin extremal} for $\Pcal_{A,B,U,f}$.  Lemma~\ref{lem:PMP} states that, for every time-optimal pair $(x,u)$ for~$\Ocp$, there exists an adjoint $p$  such that $(x,p,u)$ is a Pontryagin extremal. 
Conversely, the pair $(x,u)$ of a Pontryagin extremal need not be time-optimal, since the conditions of Lemma~\ref{lem:PMP} are merely necessary. Accordingly, in what follows, optimality will be stated explicitly whenever it is required.

\begin{remark}[Well-posedness of the adjoint equation]
For a fixed admissible pair $(x,u)\in \mathcal{A}$, the adjoint equation is a \emph{linear} Carathéodory system
\[
\dot p(t)=-M(t)^\top p(t),
\]
where
\[
M(t):=\nabla_xf_0(t,x(t))
+u_1(t)\nabla_xf_1(t,x(t))
+u_2(t)\nabla_xf_2(t,x(t))\in \R^{2\times 2}.
\]
Since $x\in W^{1,1}_{\rm loc}(\R_+,\R^2)$ its image on every compact time interval is compact. The assumptions on $f_0$ imply that $\nabla_xf_0(\cdot,x(\cdot))\in L^1((0,t_f),\R^{2\times 2})$, while the continuity of $\nabla_xf_i$ and the compactness of $U$ imply $\nabla_xf_i(\cdot,x(\cdot))u_i(\cdot)\in L^1((0,t_f),\R^{2\times 2})$, for $i=1,2$. Hence $M\in L^1((0,t_f),\R^{2\times 2})$. Therefore, standard results for linear Carathéodory systems (see~\cite[Chapters 1\&3]{Hale_ODE}) imply that every solution to~\eqref{eq:AdjointEquation} belongs to $W^{1,1}((0,t_f),\R^2)$. Moreover, for any prescribed initial condition $p(0)=p_{in}\in\R^2$ (equivalently, terminal condition $p(t_f)=p_f\in\R^2$), the system admits a unique solution.
\end{remark}

The function $h$ introduced in item~\emph{3} of Lemma~\ref{lem:PMP} can be regarded as a  surrogate adjoint state, alternative to~$p$. In fact, besides the maximum condition  and (of course) the conservation of the Hamiltonian  ({\em3.}\ and {\em4.}\  of \Cref{lem:PMP}),  also the nondegeneracy  condition {\em1.}\ and the adjoint equation \eqref{eq:AdjointEquation} of the same lemma can be rewritten in terms of $h$. To formally establish such claims, it is useful to 
introduce the following standard definitions.
\begin{itemize}[leftmargin=*]
    \item \emph{(Poisson brackets).} Given two real-valued functions   $f,g\colon \R_+\times\R^2\times\R^2\to\R$ in the variables $(t,x,p)$, the \emph{Poisson bracket} $\{f,g\}\,\,\colon\R_+\times \R^2\times\R^2\to \R$ is defined by
    \begin{equation*}
        \{f,g\}:=\langle\nabla_x f,\nabla_p g\rangle-\langle\nabla_p f, \nabla_x g\rangle,
    \end{equation*}
    where $\nabla_w$ denotes the Jacobian with respect to variable $w\in \{x,p\}$ and
    whenever the operations on the right hand side make sense. Moreover,  let us recall that, given a Pontryagin extremal $(x,p,u)$ for $\Pcal_{A,B,U,f}$
and a  differentiable  function  $f=f(t,x,p)$,  the relation 
\begin{equation}\label{eq:total_der}
\dot f=\{f,H\}+\frac{\partial f}{\partial t}
\end{equation}
holds (see \cite[Equation (10.131)]{fasano_analytical_2006} or~\cite[Chapter 8]{Arnold1989}). Note that, in the latter, all functions are composed with $x(t)$ and $p(t)$ and the left hand side denotes the total derivative 
$\dot f(t)=\frac{d}{dt}\big(f(t,x(t),p(t)\big)$.
    \item \emph{(Lie brackets).} Let $X,Y:\R_+\times\R^2\to\R^2$ in the variables $(t,x)$; the \emph{Lie bracket} $[X,Y]:\R_+\times \R^2\to \R^2$ is the time-dependent  vector field defined by
    \begin{equation*}
        [X,Y]:=(\nabla_x Y)X-(\nabla_x X)Y,
    \end{equation*}
 whenever the operations on the right hand side are defined.
\end{itemize}
Let us, moreover, introduce the  $2\times 2$ matrix-valued vector field $[f_0,F]:=([f_0,f_1], [f_0,f_2]):\R_+\times\R^2\to\R^{2\times 2}$ and denote by $J:=${$\left(\begin{smallmatrix}0&-1\\1&0\end{smallmatrix}\right)$}
the  symplectic matrix.

\begin{lemma}[PMP in terms of  $h$]\label{lem:adjh} The function $h$ of  \Cref{lem:PMP} belongs to $W^{1,1}((0,t_f),\R^2)$ and satisfies the following properties
\begin{enumerate}
     \item\label{it:NDh} \emph{(nondegeneracy)} $h(t)\ne0$ for every $t\in[0,t_f]$;
        \item \emph{(adjoint equation)}
        \begin{equation}\label{eq:hdot}
        \dot h=-D(\cdot,x,u)^\top h\ \mbox{ in }(0,t_f),
        \end{equation}
        with 
\begin{equation}\label{eq:matrixD}
D(\cdot,x,u):=-F^{-1}\Big([f_0,F]+[f_1,f_2](Ju)^\top+\frac{\partial F}{\partial t}\Big).
\end{equation}
\end{enumerate}
\end{lemma}

\begin{proof} Since, 
by definition, $h=F^\top p$ with $F:=(f_1,f_2)$, we have $h\in W^{1,1}(0,t_f)$ by the regularity of $p$, $f_1$ and $f_2$. Moreover, we always  have $h\ne 0$ because, by assumption \eqref{assF},  
  $\det F\ne0$, while $p\ne0$ by the nondegeneracy condition of \Cref{lem:PMP}. This proves assertion  {\em 1.}  

To prove {\em 2.}, let us consider the dynamics for $h_1$, $h_2$ as defined in \Cref{lem:PMP} and set $h_0:=\langle p,f_0\rangle$.  Recalling  the relation \eqref{eq:total_der} and using the equality $\{h_i,h_j\}=\langle p,[f_j,f_i]\rangle$ we have  
\begin{equation}\label{Eq: Dynamic of h}
\begin{split}
    \dot{h}_1&=\{h_1,H\}+\frac{\partial h_1}{\partial t}=\{h_1,h_0+u_1h_1+u_2h_2\}+\frac{\partial h_1}{\partial t}\\
  & =\langle p,[f_0,f_1]\rangle-u_2\langle p,[f_1,f_2]\rangle{+\langle p, \frac{\partial f_1}{\partial t}\rangle},\\
    \dot{h}_2&=\{h_2,H\}+\frac{\partial h_2}{\partial t}
    =\langle p,[f_0,f_2]\rangle+u_1\langle p,[f_1,f_2]\rangle {+ \langle p, \frac{\partial f_2}{\partial t}\rangle}.
\end{split}
\end{equation}
In both right-hand sides we can replace $p$ by observing that, by \eqref{assF} and  the definitions of $h_1$ and $h_2$ (see \Cref{lem:PMP}), we have $p^\top=h^\top F^{-1}$. By substituting in equation \eqref{Eq: Dynamic of h} we obtain
\begin{equation*}
\dot h^\top=h^\top F^{-1}\Big([f_0,F]+[f_1,f_2](Ju)^\top+\frac{\partial F}{\partial t}\Big),
\end{equation*}
and the final expression \eqref{eq:hdot} follows by taking the transpose of both sides.
\end{proof}

\begin{remark}[Other consequences of PMP]\label{rem:PMPconsequences}$\empty$
\begin{enumerate}[leftmargin=*]
\item According to the {\em maximum condition} \ref{eq_wc}.\  of \Cref{lem:PMP}, the optimal control $u$ solves the maximum problem (defining the \emph{support function}\footnote{See~\cite[Section 13]{rockafellar_convex_1997} for the formal definition.} $\sigma_U$)
$$
\sigma_U(h)=\max_{u\in U}\langle h,u\rangle, 
$$
almost everywhere. 
Setting 
$$
r(t):=\sigma_U(h(t)),
$$
we have $r(t)>0$ for every $t\in[0,t_f]$. Indeed, assuming by contradiction that $\max\{\langle h(t),u\rangle\ :\ u\in U\}\le0$, the assumption $0\in \interior U$ would imply $h(t)=0$ which has been excluded by \ref{it:NDh}.\  of  \Cref{lem:adjh}.
\item $u(t)\in\partial U$ for almost every $t\in(0,t_f)$ (see \cite[Lemma 5.3]{DRFP2027}). Moreover, introducing the {\em polar set} $$U^\circ:=
\{p\in \R^2\,\colon\,\sigma_U(p)\leq 1\},$$ 
by point 1.\ above and the homogeneity of the support function we have  $$\frac{h(t)}{r(t)}\in\partial U^\circ=
\{p\in \R^2\,\colon\,\sigma_U(p)=1\}
$$ for every $t\in[0,t_f]$ (see Appendix \ref{app:convex_analysis} for further details).
\item\label{rem:PMPconsequences4} Let us note that, since $h\in W^{1,1}((0,t_f),\R^2)$, then $r,\frac{1}{r},\frac{h}{r}\in W^{1,1}(0,t_f)$. 
Indeed, 
since the support function of a compact convex set is Lipschitz (see \cite[Lemma 1.8.10]{Schneider1993}), then $r=\sigma_U\circ h$ turns out to be absolutely continuous. Since, by item 1, $r$ is bounded away from $0$, then $1/r$ is bounded and, hence, $\tfrac{d}{dt}(1/r)=-\frac{\dot r}{r^2}$ is $L^1$, which proves that $1/r\in W^{1,1}(0,t_f)$.
\end{enumerate}
\end{remark}
\noindent To gain further insight into the conditions arising from the PMP, we now look for a convenient parametrization of $U$ and $U^\circ$.
Using the tools of convex trigonometry developed in \cite{Lokut2019,ALS2021}, we introduce the \emph{generalized trigonometric functions} $\sin_U\theta$, $\cos_U\theta$ and $\sin_{U^\circ}\theta^\circ$, $\cos_{U^\circ}\theta^\circ$, associated with the convex sets $U$ and $U^\circ$, respectively, and the corresponding angles $\theta$ and $\theta^\circ$.

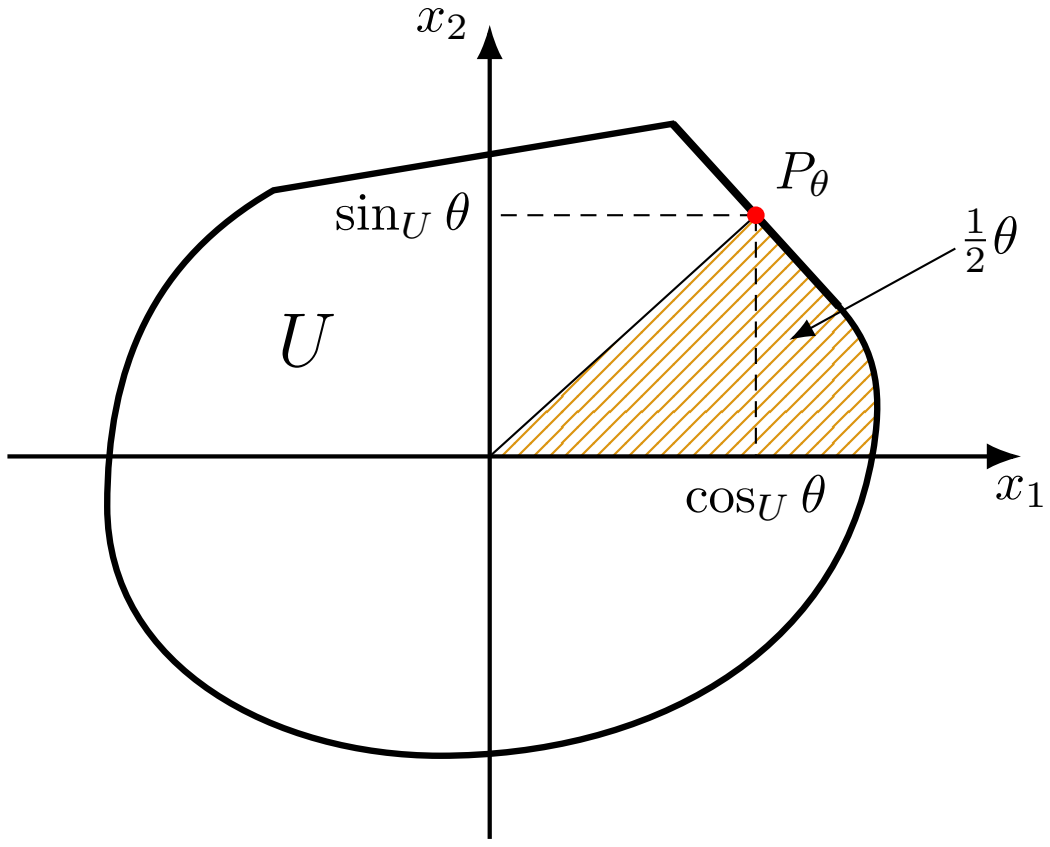
\begin{figure}[ht]
  \centering
  \begin{tikzpicture}[scale=1.1, >=Latex]
    \coordinate (O)  at (0,0);
    \coordinate (R)  at (2.3,0);     
    \coordinate (S1) at (2.1,0.9);   
    \coordinate (S2) at (1.1,2.0);
    \coordinate (P)  at ($(S1)!0.5!(S2)$);  

    \fill[pattern=north east lines, pattern color=myorange]
      (O) -- (R) to[out=80,in=312] (S1) -- (P) -- cycle;

    \draw[->, thick] (-2.9,0) -- (3.2,0) node[below] {$x_1$};
    \draw[->, thick] (0,-2.3) -- (0,2.6) node[left]  {$x_2$};

    \draw[very thick]
      (S1) -- (S2)
      to (-1.3,1.6)
      to[out=210,in=90]  (-2.3,-0.3)
      to[out=270,in=180] (-0.3,-1.8)
      to[out=360,in=260] (R)
      to[out=80,in=312]  (S1);

    \draw[line width=1.5pt] (S1) -- (S2);

    \draw (O) -- (P);
    \draw[densely dashed] (P) -- (P |- O);
    \draw[densely dashed] (P) -- (O |- P);
    \fill[red] (P) circle (1.5pt);

    \node at (-1.1,0.7) {\Large $U$};
    \node[above right] at (P) {$P_\theta$};
    \node[below] at (P |- O) {$\cos_U\theta$};
    \node[left]  at (O |- P) {$\sin_U\theta$};
    \node (3.0,1.3) at (3.0,1.3) {$\tfrac12\theta$};
    \draw[->] (2.8,1.25) -- (1.8,0.7);
  \end{tikzpicture}
  \caption{Geometric definition of the generalized trigonometric functions $\cos_U\theta$ and $\sin_U\theta$}
  \label{fig:cosU-sinU}
\end{figure}

While for the formal definition of such functions we refer to~\cite{Lokut2019,ALS2021}, we provide here the main intuition. Somehow generalizing the classical case of a circle,  given $U\subset \R^2$  convex, compact and with $0\in\interior(U)$, the functions $\cos_U\theta$ and $\sin_U\theta$ are the coordinates of the point $P_\theta\in\partial U$ cutting off a sector of area $\tfrac{1}{2}\theta$ from the positive $x$-axis. They are thus periodic with period $2\mathbb{S}(U)$, where $\mathbb{S}(U)$ denotes the planar Lebesgue measure (i.e., the area) of $U$, see Figure~\ref{fig:cosU-sinU}. The same definition can then be applied to the set $U^\circ$ (which is again convex, compact and with $0$ in its interior, by convex duality), leading to the functions $\cos_{U^\circ}$ and $\sin_{U^\circ}$.
If $U$ is the unit disk one recovers the classical functions $\cos\theta$ and $\sin\theta$.

According to \cite[Section 2.2,I]{ALS2021}, we say that the angles $\theta$ and $\theta^\circ$  \emph{correspond to each other}, and write  $\theta\leftrightarrow\theta^\circ$, if and only if the {\em generalized Pythagorean identity}
\begin{equation}
	\label{eq:main_trig}
    \cos_U\theta\cos_{U^\circ}\theta^\circ + 
	\sin_U\theta\sin_{U^\circ}\theta^\circ = 1
	\end{equation}
    holds. Generally speaking, this is not a 1-1 correspondence and for further details we refer the reader to the cited paper \cite{ALS2021}.  

The following theorem holds.

\begin{theorem}[Parametrization]\label{th:parametrization}
Consider a Pontryagin extremal $(x,p,u):[0,t_f]\to \R^2\times \R^2\times \R^2$  for $\Ocp$ and let $h=(h_1,h_2)^\top$ be defined as in \cref{eq_wc} of \Cref{lem:PMP}. Then,  there exist $\theta(t)$ and $\theta^\circ(t)$, with  $\theta(t)\leftrightarrow\theta^\circ(t)$ for a.e.\ $t$,   such that 
\begin{equation}\label{eq:change_coord}
\begin{cases}
    u_1=\cos_U\theta\ \\
    u_2=\sin_U\theta\ \\
    h_1=r\cos_{U^\circ}\theta^\circ\\
    h_2=r\sin_{U^\circ}\theta^\circ
\end{cases}\;\;{\rm a.e.}
\end{equation}
where $r=\sigma_U(h)$. 
Moreover, 
$\theta^\circ\in W^{1,1}(0,t_f)$  and satisfies   
\begin{equation}
\label{eq:prePZNE}
\dot{\theta}^\circ=\frac{h_1\dot{h}_2-h_2\dot{h}_1}{r^2}\ \mbox{ in }(0,t_f).
\end{equation}
\end{theorem}

\begin{proof} 
By 2.\ of \Cref{rem:PMPconsequences} we have 
$h(t)\in r(t)\partial U^\circ$ for every $t\in[0,t_f]$. 
Therefore, using the parametrization of $\partial U^\circ$ by the angle $\theta^\circ$,  
we have that there exists a function $t\mapsto\theta^\circ(t)$ such that
\begin{equation}\label{eq_inverse_polar_chage}
h_1(t)=r(t)\cos_{U^\circ}\theta^\circ(t)\ \mbox{ and }\ 
    h_2(t)=r(t)\sin_{U^\circ}\theta^\circ(t)\mbox{ for every }t\in[0,t_f].
\end{equation}
Since, by the {\em maximum  condition},   $h_1u_1+h_2u_2=r$ and $u\in\partial U$ a.e., using the generalized Pythagorean identity (see \eqref{eq:main_trig}), we get
$$
u_1=\cos_U\theta\quad {\rm and }\quad 
    u_2=\sin_U\theta\quad {\rm a.e.}
$$
 for an angle $\theta\leftrightarrow\theta^\circ$. This proves the first part of the statement, since the other expressions of $r$ are classical (see, for instance, \cite[Theorem 1.7.6]{Schneider1993} or \cite[Theorem 14.5]{rockafellar_convex_1997}).  

 To prove the ``moreover'' part of the statement, we follow the lines of the proof of Theorem 3 in the first arXiv version of \cite{ALS2021}, which is not included in the published version.

 Given the functions $h$, $r$ and $\theta^\circ$ satisfying \eqref{eq_inverse_polar_chage}, we have
  \begin{equation}\label{eq_area(t)}
     \theta^\circ(t) = \int_0^t (a_1(s)\dot a_2(s) - \dot a_1(s) a_2(s))\,ds + \theta^\circ(0)
  \end{equation}
 with $a(s):=(a_1(s),a_2(s)):= \frac{1}{r(s)}(h_1(s),h_2(s))$. Indeed, let us consider the sector $A(t)$ of $U^\circ$ which is swept by the vector of the point $a(s)\in\partial U^\circ$ while $s$ is moving from $0$ to $t$.  By definition, the oriented area of $A(t)$ is equal to $\frac12(\theta^\circ(t)-\theta^\circ(0))$. 
We can compute the area of $A(t)$ by using Green's theorem.  Indeed, the boundary $\partial A(t)$ consists of 3 parts: two radial segments connecting the origin with the points $a(0)$ and $a(t)$, and the absolutely continuous curve $s\mapsto a(s)$, $s\in[0,t]$ (see 3.\ of  \Cref{rem:PMPconsequences}). The whole boundary of $A(t)$ turns out then parametrized by a rectifiable curve. Thus, Green's identity  \cite[Corollary 2]{Vogt1981} applies and  \eqref{eq_area(t)} follows from the fact  that the 1-form $x\,dy - y\,dx$ vanishes on radial segments.

Finally, the regularity of $\theta^\circ$ and expression \eqref{eq:prePZNE} follow by \eqref{eq_area(t)} and the regularity of $h$, $r$ and $1/r$.
\end{proof}

\begin{theorem}[PZNE]\label{th:PZNE} Consider a Pontryagin extremal $(x,p,u):[0,t_f]\to \R^2\times \R^2\times \R^2$  for $\Ocp$.  Given a couple of corresponding  angles $\theta(t)$ and $\theta^\circ(t)$ satisfying~\eqref{eq:change_coord} (which always exist), the following {\em Polar Zermelo Navigation Equation (PZNE)} holds in $(0,t_f)$: 
\begin{equation}\label{eq:PZNEauto}
    \dot{\theta}^\circ=(\cos_{U^\circ}\theta^\circ,\, \sin_{U^\circ}\theta^\circ)F^{-1}\Big(\big([f_0,F]{+\frac{\partial F}{\partial t}}\big)\left(\begin{matrix}-\sin_{U^\circ}\theta^\circ\\\cos_{U^\circ}\theta^\circ\end{matrix}\right)+[f_1,f_2]\Big).
\end{equation}
\end{theorem}

\begin{proof} 
By~\Cref{th:parametrization} and the adjoint   equation \eqref{eq:hdot}, we get
\begin{equation*}
\dot{\theta}^\circ=\frac{h_1\dot{h}_2-h_2\dot{h}_1}{r^2}=\frac{1}{r^2}\dot{h}^\top Jh=
    \frac{1}{r^2}h^\top F^{-1}\Big([f_0,F]+[f_1,f_2](Ju)^\top{ +\frac{\partial F}{\partial t}}\Big) Jh.
\end{equation*}
Recalling that $u^\top h=\sigma_U(h)=r$ by the maximum condition, we obtain
\begin{equation*}
   (Ju)^\top Jh= u^\top J^\top Jh=u^\top h=r,
\end{equation*}
since $J^\top J=\operatorname{Id}_2$. Consequently, 
\begin{equation*}
    \dot{\theta}^\circ=
    \frac{1}{r^2}h^\top F^{-1}\Big(([f_0,F]+\frac{\partial F}{\partial t})Jh+r[f_1,f_2]\Big).
\end{equation*}
Taking into account the expression of $h$ given in \eqref{eq:change_coord} of \Cref{th:parametrization} and simplifying, we end up with Zermelo's polar equation \eqref{eq:PZNEauto}. 
\end{proof}

Equation~\eqref{eq:PZNEauto} is called \emph{polar} because it describes the
evolution of the (candidate) optimal control direction through the polar angle $\theta^\circ$.
Moreover, it is called \emph{Zermelo equation} since it can be seen as a  generalization of  the classical navigation equation proposed in 1931 by Ernst Zermelo,
which is recovered in the simple case $U=U^\circ=\overline{\mathbb{B}_R(0)}$ and
$F=(f_1,f_2)=\operatorname{Id}_2$ (the identity matrix). Indeed, in this case, the correspondence
$\theta\leftrightarrow\theta^\circ$ is the identity, and the equation reduces to
\[
\begin{aligned}
\dot \theta(t)&=-\begin{pmatrix}
\cos\theta(t)\\
\sin\theta(t)
\end{pmatrix}^\top  \nabla_xf_{0}(t,x(t))\begin{pmatrix}
- \sin\theta(t)\\
\;\cos\theta(t)
\end{pmatrix},
\end{aligned}
\]
which, once the right-hand side is expanded, is exactly the {\em classical Zermelo navigation equation}   \cite{ZermeloII} (see also \cite{Mania1937}).  For a more detailed discussion on this classical problem we refer also to~\cite[Section 6]{DRFP2027}
and references therein.

\subsection{A non-parametric Zermelo-like equation}

In this subsection we derive a non-parametric version of Zermelo Navigation Equation (ZNE), which extends the results obtained in \cite[Lemma 5.8]{DRFP2027}. It is called \emph{non-parametric} because it gives conditions directly on the (candidate) optimal control $u$, independently of any parametrization of the set $\partial U$. This contrasts with~\eqref{eq:PZNEauto}, where the conditions were expressed through the chosen parametrization (for $\partial U$ and $\partial U^\circ$) induced by the generalized trigonometric angles $\theta$ and $\theta^\circ$. In the following lemma, $\omega(u,v):=v^\top Ju$ denotes the standard symplectic form.

\begin{lemma}[Non-parametric ZNE]\label{lem:geoZNE} Suppose that, besides \Cref{Assump:BasicVectorFields}, $f_0,f_1,f_2\in C^2$ jointly in $t$ and $x$. Consider a Pontryagin extremal $(x,p,u):[0,t_f]\to \R^2\times \R^2\times \R^2$  for $\Ocp$   
 and let $I\subseteq(0,t_f)$ be an open and non-empty interval such that  $\sigma_U\in C^3$ in  an open neighborhood $\mathcal{H}$ of $h(I)$. Then $u\in C^2(I,\R^2)$ and the following  {\em non-parametric Zermelo navigation equation} holds 
\begin{equation}
    \label{eq:ZNElemma}
\omega\big(\dot u,\ddot u-D(\cdot,x,u)
\dot{u}
\big)=0\quad\mbox{ in }I,
\end{equation}
where $D(\cdot,x,u)$ is the $2\times 2$ matrix-valued function defined in \eqref{eq:matrixD}. Moreover, if $f_i\in C^k(I\times\R^2,\R^2)$ and $\sigma_U\in C^{k+1}(\mathcal{H})$, then  $u\in C^{k}(I,\R^2)$ ($k\in\N\setminus\{0\}$).
\end{lemma}

\begin{proof} The proof proceeds along the same lines as that of \cite[Lemma 5.8]{DRFP2027}. 
Under our assumptions the subdifferential of $\sigma_U$ is a gradient and the  maximum condition \eqref{eq:Weierstrass} becomes
\begin{equation}\label{eq:u_in_subdiff_sigma_U}
u(t)=\nabla\sigma_U(h(t)).
\end{equation}
Since  $h\in W^{1,1}(I,\R^2)$  (see \Cref{lem:adjh}), the regularity of  $\sigma_U$ implies that 
the composition on the right hand  side returns a function  $u\in W^{1,1}(I,\R^2)$.  Hence, we can differentiate equation \eqref{eq:u_in_subdiff_sigma_U} obtaining
\begin{equation}
    \label{eq:udot=D2}
\dot u(t)=D^2\sigma_U(h(t))\,\dot h(t).
\end{equation}
On the other hand, by the regularity of $u$ and $f_i$ ($i=0,1,2$),  the state equation implies $x\in C^1(I,\R^2)$. Thus, by the adjoint equation \eqref{eq:hdot}, we have $h\in C^1(I,\R^2)$, which (by \eqref{eq:udot=D2}) implies  $u\in C^1(I,\R^2)$ and, hence, $x\in C^2(I,\R^2)$. By using \eqref{eq:hdot} again we get $h\in C^2(I,\R^2)$ which (by \eqref{eq:udot=D2}) implies  $u\in C^2(I,\R^2)$.

Since $\sigma_U$ is $1$-homogeneous, by Euler's homogeneous function theorem we have {$\inp{\nabla\sigma_U(h)}{h}=\sigma_U(h)$ and, differentiating w.r.t.\ $h$, we get
$D^2\sigma_U(h)\,  h=0$.} By putting all these together and using the symmetry of the Hessian $D^2\sigma_U(h)$,   
we obtain  
\begin{equation}\label{eq_orthupp_Uconvex}
    \inp{h(t)}{\dot u(t)}=\inp{h(t)}{D^2\sigma_U(h(t))\,\dot h(t)}=\inp{D^2\sigma_U(h(t))h(t)}{\dot h(t)}
    =    0\ \text{  for all $t\in I$.} 
    \end{equation}
  Since  $u\in C^2(I,\R^2)$,  we can differentiate also the  equality $\inp{h(t)}{\dot u(t)}=0$, and using equation \eqref{eq:hdot} we obtain
 \begin{eqnarray}\label{eq_ortho2} 
0&=&
\dot h^\top\dot u+h^\top\ddot u=
h^\top F^{-1}\Big([f_0,F]+[f_1,f_2](Ju)^\top+\frac{\partial F}{\partial t}\Big)\dot u+h^\top\ddot u\nonumber\\
&=&
\inp{h}{F^{-1}\Big([f_0,F]+[f_1,f_2](Ju)^\top+\frac{\partial F}{\partial t}\Big)\dot{u}
+\ddot u}\ 
\mbox{  in $I$.}
\end{eqnarray}
In dimension $n=2$, equations \eqref{eq_orthupp_Uconvex} and   \eqref{eq_ortho2} imply Zermelo navigation equation 
\eqref{eq:ZNElemma}. 
The “moreover” part of the statement follows by iterating the above arguments. 
\end{proof}

\begin{remark}[Relation between the non-parametric and the polar ZNE]
$\empty$\begin{enumerate}[leftmargin=*]
\item By using the parametrization \eqref{eq:change_coord} given by \Cref{th:parametrization} to substitute $u$ 
in the non-parametric Zermelo equation \eqref{eq:ZNElemma} 
we obtain
$$
\omega\big(\dot u,\ddot u)=\dot\theta^2\dot\theta^\circ
$$
and 
\begin{eqnarray*}
&&\omega\big(\dot u,
F^{-1}\Big([f_0,F]+[f_1,f_2](Ju)^\top+\frac{\partial F}{\partial t}\Big)\dot{u}
\big)=\\
&&\qquad\qquad
=-\dot\theta^2(\cos_{U^\circ}\theta^\circ,\, \sin_{U^\circ}\theta^\circ)F^{-1}\left(([f_0,F]{+\frac{\partial F}{\partial t}})\left(\begin{matrix}-\sin_{U^\circ}\theta^\circ\\\cos_{U^\circ}\theta^\circ\end{matrix}\right)+[f_1,f_2]\right),
\end{eqnarray*}
that is,
$$
\dot\theta=0\mbox{ or the polar ZNE holds}.
$$
\item Nevertheless, this observation does not yield an equivalent derivation of the polar ZNE, since the non-parametric ZNE \eqref{eq:ZNElemma} was established under additional regularity assumptions on the support function of $U$ and the vector fields $f_0,f_1,f_2$ which  are not required for deriving the polar ZNE~\eqref{eq:PZNEauto}.  
\item The non-parametric ZNE can be used in conjunction with a suitable parametrization of the boundary (even  different from the one given by \eqref{eq:change_coord}), in the spirit of \cite[Section 6]{DRFP2027}, potentially providing alternative tools for the numerical solution of navigation problems in which the 
evolution of wind and sea current fields is known in advance.
\end{enumerate}
\end{remark}

\section{Necessary conditions for singular regimes}\label{subsec:SingularGeneral}

In this section, we provide necessary conditions for the occurrence of \emph{singular regimes}, which are formally defined below.  The relevant preliminaries from planar convex geometry are collected in Appendix \ref{app:convex_analysis}. Let us just recall here that, given  $x,y\in\R^2$, we denote by $\llbracket x,y\rrbracket={\rm co}(x,y)$ the convex hull  of the set $\{x,y\}$ and by $S={\rm ri}\llbracket x,y\rrbracket$ its relative interior, also called the {\em open segment} with endpoints $x$ and $y$ and sometimes denoted by $(x,y)$. Accordingly, 
$\overline{S}=\llbracket x,y\rrbracket$.

\begin{notation}\label{ass:m_segments}
Given  a compact convex body  $U\subset\R^2$, we denote by 
 $\Scal=\{S_i\}_{i\in \Ical}$ the (possibly empty) family of  the  relative interiors of the one-dimensional exposed faces  of $U$. Each element $S_i$ of $\Scal$ is called a {\em (maximal)  open segment of $\partial U$}. 
 Moreover, for every $i\in\Ical$
we denote by $N_i$ the normal cone to $U$ at any point of $S_i$, which does not
depend on the chosen point, and we set $\Ncal:=\{N_i\}_{i\in\Ical}$.
\end{notation}

With a slight abuse of notation (and since it does not generate any ambiguity) we denote by the same symbol  $\Ncal$ also the {\em union} of the family $\Ncal$ and by $\UNbar$ its closure.
 
Since $U$ is planar, the supporting line at every point of $S_i$ is unique, and $N_i$ is a ray independent of the chosen point $u\in S_i$ (see \cite[Lemma 5.16]{DRFP2027}). Moreover, distinct segments have distinct normal directions, so that
\(
N_i\cap N_j=\{0\}
\) whenever \(i\neq j
\). 
Finally, it is well known that $\Scal$ is at most countable
(see \cite[Theorem 2.3.1]{Schneider1993}). 

\begin{definition}[Regular and singular regimes]\label{def:regimes}
  Let  
  $(x,p,u)$ be a Pontryagin extremal   for problem $\Pcal_{A,B,U,f}$ 
     and let $h=(h_1,h_2)$ be defined, as in \Cref{lem:PMP}, by $h_1=\langle p,f_1\rangle$ and $h_2=\langle p,f_2\rangle$. 
    A non-empty open subinterval $I$ of $(0,t_f)$ is called, \emph{with
    respect to the chosen extremal $(x,p,u)$},  a:
    \begin{enumerate}
    \item\label{it:reg_reg} 
     {\em (weakly)   regular regime} if $h(t)\in\R^2\setminus\UNbar$ for  a.e.\ $t\in I$; a regular regime is said to be {\em strongly regular} if  the latter condition is satisfied for every  $t\in I$; \item\label{it:sing_reg}  {\em singular regime} if $h(t)\in \UN$ for every $t\in I$.
    \end{enumerate}   
In case \ref{it:reg_reg}. (respectively \ref{it:sing_reg}.) we also say that a regular (respectively,  singular) regime occurs in the interval $I$. 
\end{definition}

{We emphasize that the notions introduced in Definition~3.1
depend on the extremal $(x,p,u)$ under consideration and,
in general, not solely on the corresponding (optimal)
pair $(x,u)$. 

We illustrate this point with an elementary yet instructive example. 
Consider  problem~$\Ocp$ with $A=(0,0)$, $B=(1,1)$, $f_0=0$ and $F=(f_1,f_2)=\operatorname{Id}_2$, so that the state equation reduces to $\dot x=u$. We also set $U=[-1,1]^2$, i.e., the unit ball of the
$\infty$-norm (the unit square).
It is clear that the optimal trajectory lies on the straight line joining $A$ and $B$; more precisely, the \emph{unique} time-optimal pair $(x^\ast, u^\ast)$ is given by
\[
\begin{cases}
u^\ast(t)=(1,1),\\
x^\ast(t)=(t,t),
\end{cases}\quad\mbox{ for a.a.}\ t\in [0,1],
\]
with optimal final time $t_f=1$. Let us now characterize the adjoint states  associated with
this optimal pair. In this case, the adjoint equation~\eqref{eq:AdjointEquation} reduces to $\dot p=0$, so that any adjoint state associated with $(x^\ast,u^\ast)$ must be constant in $[0,1]$. Denoting its constant value by $p^\ast\in \R^2$, the remaining
conditions for the triple to be a Pontryagin extremal, namely items~\emph{1}\ and \emph{3}~in~\Cref{lem:PMP} are equivalent to
\[
p^\ast\in N_U(u^*)\setminus\{0\}=\{(p_1,p_2)\in\R^2\setminus\{0\}\, :\, p_1,p_2\ge 0\}.
\]
Thus, every triple  $(x^\ast, p^\ast, u^\ast)$ with  constant $p^\ast$  satisfying the above inclusion is a Pontryagin
extremal for the problem under consideration.
 By definition, if we choose, for instance, $p^\ast=e_1$,
the interval $I=(0,1)$ constitutes a \emph{singular} regime,
since $e_1$ is normal to the vertical exposed face of $U$,
namely $\llbracket(1,-1),\,(1,1)\rrbracket$.
On the other hand, if $p^\ast=(1,1)$, the entire interval
$I=(0,1)$ is a \emph{regular} regime.  This example shows that, even when the time-optimal pair
$(x^\ast,u^\ast)$ is unique, it may admit multiple adjoint
states, and the classification of regimes as regular or
singular may depend on the choice of the adjoint state.
}

Generally speaking, when  a singular regime arises, the first-order optimality condition provided by \Cref{lem:PMP} fails to uniquely determine the optimal control $u$. Indeed, in a singular regime,  since $h(t)\in\mathcal{N}$, the maximization problem in~\eqref{eq:Weierstrass} admits multiple maximizers (i.e., $ \argmax_{u\in U}\,\inp{h(t)}{u}$ is not a singleton), so that the maximum condition does not uniquely identify $u(t)$. Rather, it only constrains the optimal control to lie 
on the  one-dimensional exposed face of $U$ 
whose normal direction is aligned with $h(t)$.

\begin{remark} It is worth noting that \Cref{def:regimes} is a generalization of  \cite[Definition 5.5]{DRFP2027}. Indeed, they coincide in the setting of the latter, that is in the case in which $F=\operatorname{Id}_2$ (the identity matrix of $\R^{2\times 2}$),  for singular and strongly regular regimes. Let us moreover note that, with \Cref{def:regimes}, it may happen that a weakly regular regime  splits into the union of two or more strongly regular regimes separated by points (called contiguous regular regimes in  \cite{DRFP2027}).  An analogous distinction is not needed when  defining singular regimes, since the absolute continuity and non-vanishing of $h$ imply that the possible exceptional set would be empty.  
\end{remark}

\begin{remark}[Non-exhaustiveness of the classification]\label{rem:nonexhaustive}
The regimes in \Cref{def:regimes} need not cover $(0,t_f)$, not even up to a null set. Let us clarify this point  with a simple example.
Let $U=[-1,1]^2$, let $F=\mathrm{Id}_2$ and let $C\subset[0,1]$ be a closed set with empty interior,  positive
measure and $0\in C$ (a Smith--Volterra--Cantor set). Choose $\psi\in C^\infty(\R)$ with $0\le\psi<\pi/2$ and
$\psi^{-1}(0)=C$ (any closed set is the zero set of a smooth function), and set
\[
f_0(t,x):=\dot\psi(t)\,Jx .
\]
Since $\nabla_x f_0=\dot\psi J$ and $J^\top=-J$, the adjoint equation reads $\dot p=\dot\psi(t)Jp$, whose solution
with $p(0)=e_1$ is $p(t)=R(\psi(t))e_1$ where $R(\psi)$ denotes the counterclockwise rotation by the angle $\psi$. Here $h=F^\top p=p$, and $\psi(t)\in[0,\pi/2)$ gives:
\begin{itemize}
\item for $t\in C$, $h(t)=e_1$, which is normal to the face $\{u_1=1\}$ of $U$;
\item for $t\notin C$, $h(t)$ lies in the open first quadrant, hence outside $\mathcal N$, and the maximizer of
      $\langle h(t),\cdot\rangle$ on $U$ is the vertex $(1,1)$.
\end{itemize}
Let $u(t)$ be any measurable function with values in $\{1\}\times [-1,1]$ for $t\in C$ and $u(t):=(1,1)$ for $t\notin C$, and let
$x$ solve the state equation from some $x(0)$. With $A=\{x(0)\}$ and $B=\{x(1)\}$, the triple $(x,p,u)$ is a
Pontryagin extremal on $[0,1]$. Since $C$ has empty interior, no open subinterval of $(0,1)$ is a singular regime.
Moreover, every open interval meeting $C$ in a set of positive measure fails to be weakly regular. The regular
regimes therefore cover only $(0,1)\setminus C$, and the set $C$, of positive measure, is left unclassified. In fact, 
on $C$ the control is not uniquely determined by the maximum condition, exactly as in a singular regime.

Situations of this kind are, however, non-generic, and they do not occur in the examples considered in this paper. For this reason we keep the interval-based definitions. They allow us to differentiate the necessary conditions along a singular arc (see \Cref{Thm:HigOrderSingular}), and they considerably simplify the exposition.
\end{remark}

The relation between weakly and strongly regular regimes is further clarified by the following proposition.

\begin{proposition}\label{prop:weak_strong_reg}
Any weakly regular regime is the union of at most countably many strongly regular regimes, up to a null set. 
\end{proposition}

\begin{proof}
Let $I$ be a weakly regular regime and let
$N=\{t\in I:h(t)\in\UNbar\}$ be the corresponding exceptional null set. Since $\UNbar$ is closed and $h$ is continuous, then $N$ is relatively closed in $I$. Since $I$ is open, then  $I\setminus N$ is open in $\R$ and can therefore be written as the union
of at most countably many pairwise disjoint open
intervals. Each of these intervals is a strongly
regular regime, which proves the claim.
\end{proof}

The following result, which generalizes \cite[Theorem 5.9]{DRFP2027}, holds. 

\begin{theorem}
\label{th:char_u_convex-case}  Let 
 $(x,p,u)$ be a Pontryagin extremal  for problem $\Pcal_{A,B,U,f}$.
   The following statements hold:
    \begin{enumerate}[leftmargin=*]
    \item\label{th:regular}{\em(regular regimes)}  if $I$ is a strongly regular regime then $u\in C(I,\ext(U))$; if, moreover,  $f_i\in C^2(\R_+\times\R^2,\R^2)$, $i=0,1,2$, and  $\sigma_U\in C^3(\mathcal{H})$ where $\mathcal{H}$ is an open neighborhood of $h(I)$, then 
    $u\in C^2(I,\ext(U))$ 
  and satisfies  the   {\em (non-parametric) Zermelo navigation equation} \eqref{eq:ZNElemma} in $I$; 
    \item\label{item_charth_sing} {\em(singular regimes)} if $I$ is a singular regime then there exists 
    $i\in \Ical$  
     such that 
     $u(t)\in \overline{S_{i}}$ for a.a.\ $t\in I$.
    \end{enumerate}
\end{theorem}

\begin{proof} The proof proceeds along the same lines as that of \cite[Theorem 5.9]{DRFP2027}.

Let us prove {\em1.} In regular regimes, 
  by Lemma 5.3 in \cite{DRFP2027},  the subdifferential $\partial\sigma_U$ 
is single valued, it belongs to $\ext(U)$ and is continuous, as well as  $h$ (see Lemma \ref{lem:adjh}). By the maximum condition $u(t)=\partial\sigma_U(h(t))$ it immediately follows that $u$ is continuous and the first part of {\em1.}\ is proved.   

Under the additional  assumption that $\sigma_U$ be
  of class  $C^3$  in  an open neighborhood $\mathcal{H}$ of $h(I)$, Lemma \ref{lem:geoZNE} applies and we get $u\in C^2(I,\R^2)$ and Zermelo equation \eqref{eq:ZNElemma} holds.

Part {\em2.}\ of the statement follows by the definition of singular regime and Lemma 5.3 of \cite{DRFP2027}.
\end{proof}

\begin{remark}[Role of singular regimes and eigenvector necessary condition]\label{rem:sing}$\empty$
    \begin{enumerate}[leftmargin=*]
\item Ruling out singular regimes is particularly relevant in connection with non-convex control sets. Indeed,  
 if $(0,t_f)$ is a weakly regular regime (i.e.\
$|h^{-1}(\UNbar)|=0$), then, by \Cref{prop:weak_strong_reg},
it is the union of at most countably many strongly regular
regimes, up to a null set. By Theorem
\ref{th:char_u_convex-case}, the corresponding control takes
values a.e.\ in the set of extreme points of $U$.
Therefore, if the control is optimal for problem $\Pcal_U$,
it remains optimal for any problem $\Pcal_V$ with a compact,
possibly non-convex, control set $V$ whose convex hull is $U$,
since $\operatorname{ext}(U)\subseteq V\subseteq U$.
This observation clarifies and generalizes \cite[Theorem 9.1]{DRFP2027}.
\item Let us note that, when $F=\operatorname{Id}_2$, we have $D(t,x,u)=\nabla_x f_0(t,x)$ and the ZNE~\eqref{eq:ZNElemma} reduces to equation $(16)$ of \cite{DRFP2027}. Consequently, the necessary condition for the existence of a singular regime given by Theorem~5.13 of \cite{DRFP2027} holds by substituting the gradient of the current field by the matrix $D(\cdot,x,u)$. Explicitly, if a singular regime occurs in an interval $I$, then there exist $i\in\Ical$ and $\mu\in W^{1,1}(I,\R\setminus\{0\})$ such that $h(t)=\mu(t)\nu_i$ on $I$, where $\nu_i$ is the exterior unit vector normal to $S_i$. Substituting in the adjoint equation~\eqref{eq:hdot} we get
\[
-\frac{\dot\mu(t)}{\mu(t)}\,\nu_i=D(t,x(t),u(t))^\top\nu_i \qquad \text{for a.e. } t\in I,
\]
that is, the normal $\nu_i$ to the segment $S_i$ is an \emph{eigenvector} of $D(t,x(t),u(t))^\top$ for a.e.\ $t\in I$. This necessary condition involves $u$, which is typically unknown. Nevertheless, this dependence on $u$ can be removed, as shown in point~\emph{a.}\ of \Cref{Prop:SingularRegimes} below.
\end{enumerate}
\end{remark}
\noindent The following result characterizes singular regimes: the adjoint direction is constant, the control lies on the corresponding exposed 1d-face, and a $u$-independent necessary condition holds.   It is derived from the polar Zermelo navigation equation of \Cref{th:PZNE}.

\begin{proposition}[Necessary condition for a singular regime]\label{Prop:SingularRegimes}
Let 
  $(x,p,u)$ be a Pontryagin extremal  for problem $\Pcal_{A,B,U,f}$ and suppose that $I\subseteq (0,t_f)$ is a singular regime. Then $\frac{h(t)}{r(t)}=:v\in\R^2$ is constant in $I$ and the following hold.
\begin{enumerate}
    \item[a.] $v$ is an exposed point of $U^\circ$ lying on the normal cone to a one-dimensional exposed face of $U$, and it satisfies
    \begin{equation}\label{eq:NecessaryCondition}
    v^\top F^{-1}\left ([f_0,F]+\frac{\partial F}{\partial t}\right )Jv +[f_1,f_2]^\top F^{-\top}v=0\;\;\; \mbox{ in } I.
    \end{equation}
    \item[b.] the control $u:[0,t_f]\to \R^2$ satisfies
    \begin{equation}\label{Eq:ControlOnSegment}
    v^\top u(t)=1\;\;\text{ and }\;\;u(t)\in \partial U \;\;\text{for a.a.}\ t\in I,
    \end{equation}
    i.e., $u$ lies on the one-dimensional exposed face of $U$ normal to $v$  a.e.\ on $I$.
\end{enumerate}
\end{proposition}

\begin{proof}
Since $I$ is a singular regime, $h(t)\in\Ncal$ for every $t\in I$. As already noted in 2.\ and~3.\ of \Cref{rem:PMPconsequences}, the  function $h/r$ is continuous on $I$ and the image belongs to $\mathcal{N}\cap \partial U^\circ$. Since $\Ncal$ is at most countable and the intersection of any normal cone with the boundary of $U^\circ$ is a single point,  the set $\mathcal{N}\cap \partial U^\circ$ is  totally disconnected. Hence 
the continuous function $h/r$ must be constant, which proves the first part of the statement. 

By \Cref{lem:isolated_extreme} in appendix, the constant $v=h/r\in\R^2$ is an exposed point of  $U^\circ$.  We can thus write $v=(\cos_{U^\circ}\theta_v^\circ,\, \sin_{U^\circ}\theta_v^\circ)$ for an angle $\theta_v^\circ\in\R$. We then have that $\theta^\circ\equiv\theta_v^\circ$ in $I$, and the polar Zermelo equation~\eqref{eq:PZNEauto} implies that $v$ satisfies~\eqref{eq:NecessaryCondition}, as claimed. Recalling that $v=\frac{h(t)}{r(t)}$ on $I$, the fact that any optimal control satisfies~\eqref{Eq:ControlOnSegment} directly follows by the maximum condition \emph{3.} in Lemma~\ref{lem:PMP}.
\end{proof}

 The last part of the previous proof yields the following corollary.

\begin{corollary}[Polar necessary condition for singular regimes]\label{cor:sing}
Under the hypotheses and notation of \Cref{Prop:SingularRegimes}, if $I$ is a singular regime then $\theta^\circ$ is constant in $I$.  
\end{corollary}

Moreover, we note that the constant value $\theta^\circ$ in Corollary~\ref{cor:sing} must be a point where the correspondence $\theta^\circ \leftrightarrow \theta$ is set-valued, i.e., where several values of $\theta$ correspond to the same $\theta^\circ$. {These values of $\theta$ parametrize the one-dimensional exposed face in $\partial U$ normal to the vector $(\cos_{U^\circ}(\theta^\circ),\,\sin_{U^\circ}(\theta^\circ))$.} 

For the specific classes of systems considered below, in which the vector fields possess additional structural properties (e.g., independence of time or of the state), the above necessary condition for singular regimes will be made explicit. This will provide a more concrete geometric interpretation of the condition and, in some cases, shed light on the existence of singular regimes. In particular, it may yield effective criteria not only for identifying situations in which singular regimes can occur, but also, and perhaps more importantly, for \emph{ruling out} their occurrence, as illustrated by the example in the following section.

\section{An example inspired by sailing navigation (cone generated by \texorpdfstring{$SO(2)$}{SO(2)})}\label{sec:sailing_example}

In this section we specialize the results to the case in which $F:\R_+\times\R^2\to \R^{2\times 2}$ is smooth, and takes values in the cone generated by $SO(2)$, i.e.
\[
F(t,x)\in \{\lambda S\in M_{2\times 2 }(\R)\;\vert\;\lambda \geq 0, S\in SO(2)\},\;\;\;\forall\;(t,x)\in \R_+\times\R^2.
\]
This framework is motivated by the minimum-time sailboat problem, in which the wind is modeled through a linear transformation $F(t,x)$. The matrix $F(t,x)$ acts on the admissible velocity set, inducing dilations that reflect variations in wind magnitude and rotations corresponding to changes in wind direction (see~\Cref{rem:FU}).
We thus write
\[
F(t,x)=\lambda(t,x)\begin{pmatrix}
\cos\beta(t,x) & -\sin\beta(t,x)\\
\sin\beta(t,x) & \cos\beta(t,x)
\end{pmatrix}=:\lambda(t,x) R(\beta(t,x))
\]
with $\lambda \in \mathcal C^1(\R_+\times\R^2,\R_+)$, $\lambda>0$ everywhere (consistently with condition~\eqref{assF} in Assumption~\ref{Assump:BasicVectorFields}) and $\beta \in \mathcal C^1(\R_+\times\R^2)$.
We collect below some formulas that will be used in what follows:
\[
F^{-1}=\tfrac{1}{\lambda}R^\top(\beta),\qquad
\frac{\partial F}{\partial t}=\frac{\partial\lambda}{\partial t}R(\beta)+\lambda\,\frac{\partial\beta}{\partial t}R(\beta)J,
\]
\[
[f_0,F]=\langle\nabla\lambda,f_0\rangle R(\beta)+\lambda\langle\nabla\beta,f_0\rangle R(\beta)J-\lambda\nabla f_0\, R(\beta),\qquad
[f_1,f_2]=\lambda\,(J\nabla\lambda-\lambda\nabla\beta),
\]
where $\nabla=\nabla_x$. Note also that $R(\beta)R(\alpha)=R(\alpha)R(\beta)$ for all $\alpha,\beta$, that $J=R(\tfrac{\pi}{2})$, and that $\langle w,Jw\rangle=0$ for every $w\in\R^2$. Hence, setting
\[
\xi:=R(\beta)\begin{pmatrix}\cos_{U^\circ}\theta^\circ\\ \sin_{U^\circ}\theta^\circ\end{pmatrix},
\]
the polar Zermelo equation \eqref{eq:PZNEauto} in this case reads
\begin{equation}\label{eq:PZNE_Fwind}
\dot \theta^\circ=-\,\xi^\top \nabla f_0\, J\xi-\Big(\frac{\partial\beta}{\partial t}+\langle\nabla\beta,f_0\rangle\Big)\|\xi\|^2-\langle\nabla\lambda,J\xi\rangle-\lambda\langle\nabla\beta,\xi\rangle,
\end{equation}
where $\theta^\circ=\theta^\circ(t)$, $\beta=\beta(t,x(t))$, $\lambda=\lambda(t,x(t))$, $f_0=f_0(t,x(t))$. The first two terms come from $[f_0,F]+\frac{\partial F}{\partial t}$, the last two from $[f_1,f_2]$.

\begin{remark}[Classical Zermelo equation ``with wind'']
Let us note that, if $U=U^\circ$ is the unit ball of $\R^2$, the correspondence $\theta\leftrightarrow \theta^\circ$ is the identity, the functions $\cos_U,\sin_U$ coincide with the standard trigonometric functions, $u=(\cos\theta,\sin\theta)$ and $\xi=(\cos\gamma,\sin\gamma)^\top$ with $\gamma:=\theta+\beta$. Since $\dot x=f_0+\lambda\xi$, along the trajectory we have $\dot\beta=\frac{\partial\beta}{\partial t}+\langle\nabla\beta,f_0\rangle+\lambda\langle\nabla\beta,\xi\rangle$, and equation \eqref{eq:PZNE_Fwind} becomes an equation in $\gamma$:
\[
\dot \gamma=-\begin{pmatrix}
\cos\gamma\\
\sin\gamma
\end{pmatrix}^\top \nabla f_0 \begin{pmatrix}
-\sin\gamma\\
\cos\gamma
\end{pmatrix}-\Big\langle\nabla\lambda,\begin{pmatrix}
-\sin\gamma\\
\cos\gamma
\end{pmatrix}\Big\rangle,
\]
which is the classical Zermelo Navigation Equation, plus a correction term due to the (gradient of the) magnitude of the wind $\lambda$. The wind direction $\beta$ only enters through the change of variable $\gamma=\theta+\beta$, as expected since $R(\beta)U=U$.
\end{remark}

In general, in the polar Zermelo equation \eqref{eq:PZNE_Fwind} the functions $\beta$, $\lambda$ and $f_0$ depend on $x$. This means that such equation is coupled with the state equation. Nevertheless, when the former are independent of $x$, the equations decouple and computations become easier.
We present now an example of this kind, inspired by sailing navigation, that illustrates how an optimal control can be explicitly determined by first ruling out
singular regimes and then integrating the polar Zermelo
equation~\eqref{eq:PZNEauto}.

\begin{example}[Pure wind rotation]\label{ex:convex_1segment}
Let us consider the minimum time problem in the absence of current, i.e.\ $f_0=(0,0)$, but with a counterclockwise rotation of the wind, that is $f_1(t)=(\cos (\delta t),\sin (\delta t))$, $f_2(t)=(-\sin (\delta t),\cos (\delta t))$ with $\delta>0$.
According to \eqref{eq:PZNE_Fwind} with $\lambda\equiv 1$ and $\beta(t,x)=\delta t$, the polar Zermelo equation~\eqref{eq:PZNEauto} turns out to be
\begin{equation}\label{eq:PZNE_sail}
\dot\theta^\circ=-\delta(\cos_{U^\circ}^2\theta^\circ+\sin^2_{U^\circ}\theta^\circ).
\end{equation}
The right-hand side is strictly negative, since, 
by \eqref{eq:change_coord} and Remark~\ref{rem:PMPconsequences}, it is equal to $-\delta \tfrac{\|h\|^2}{r^2}$. Thus,  $\theta^\circ$ is strictly decreasing.

Let us now choose the control set
$$U=\{(u_1,u_2)\in\R^2\ :\ u_1^2+u_2^2\le1,\ u_1+u_2\le 1\}$$
that represents the convex hull of an idealized admissible velocity set for a sailboat. In this framework, the monotonicity of $\theta^\circ$ (implied by the polar ZNE) is consistent with a conventional sailing strategy: when the wind shifts to the left, one should first head towards the left side of the course before turning to the right (see, e.g., \cite[Chapitre 6]{RD2000}). Moreover, when the wind direction remains constant (that is, e.g., when $F=\operatorname{Id_2}$), it is well known that singular regimes may arise (see \cite[Remark 8.4]{DRFP2027}). By contrast, when the wind rotates, as in the case considered here, singular regimes are ruled out by \Cref{cor:sing}, since $\theta^\circ$ cannot be constant.

In the sequel, we consider the particular problem of reaching $B=(2,2)$ from $A=(0,0)$ when the rotation is not too fast. In this case, we shall see that the absence of singular regimes, combined with the monotonicity of $\theta^\circ$, has the further consequence that the optimal strategy involves a single tacking maneuver. This is again consistent with common regatta strategies.

\begin{figure}[h!]
\centering
\begin{tikzpicture}[scale=1.5, >=Stealth]
  \begin{scope}
  \filldraw[very thick, fill=black!5!blue!8!, draw=black!70!black] (0,1) arc[start angle=90, end angle=360, radius=1] -- cycle;
    \draw[gray!40, thick,dashed] (0,0) -- (2.1,2.1);
    \draw[gray, ->] (-1.2,0) -- (2.2,0);
    \draw[gray, ->] (0,-1.2) -- (0,2.2);
 
    \node[font=\footnotesize, above left]  at (0,1) {$1$};
    \node[font=\footnotesize, below right] at (1,0) {$1$};
    \node[font=\large] at (-0.5,0.4) {$U$};
    \fill (0,0) circle (1pt) node[below right, font=\normalsize] {$A$};
    \fill (2,2) circle (1pt) node[below right, font=\normalsize] {$B$};
  \end{scope}
  \begin{scope}[xshift=4.5cm]
   \filldraw[very thick, fill=black!5!red!5!, draw=black!70!black] (0,1) arc[start angle=90, end angle=360, radius=1] -- (1,1) -- cycle;
    \draw[gray, ->] (-1.2,0) -- (1.8,0);
    \draw[gray, ->] (0,-1.2) -- (0,2.2);
   
    \draw[orange!90!black, thick, ->] (0,0) -- (0.97,0.97);
    \filldraw[fill=black!50!white, draw=black!70!black] (1,1) circle (0.5pt);
    \node[orange!90!black, font=\normalsize, above, inner sep=5pt] at (1,1) {$v$};
    \node[font=\footnotesize, above left]  at (0,1) {$1$};
    \node[font=\footnotesize, below right] at (1,0) {$1$};
    \node[font=\large] at (-0.48,0.4) {$U^\circ$};
  \end{scope}
\end{tikzpicture}
\caption{The sets $U$ and $U^\circ$ in Example~\ref{ex:convex_1segment}. In orange, the exposed point $v$ of $U^\circ$ corresponding to the one-dimensional exposed face  of~$U$.}\label{fig:sail_1segment}
\end{figure}
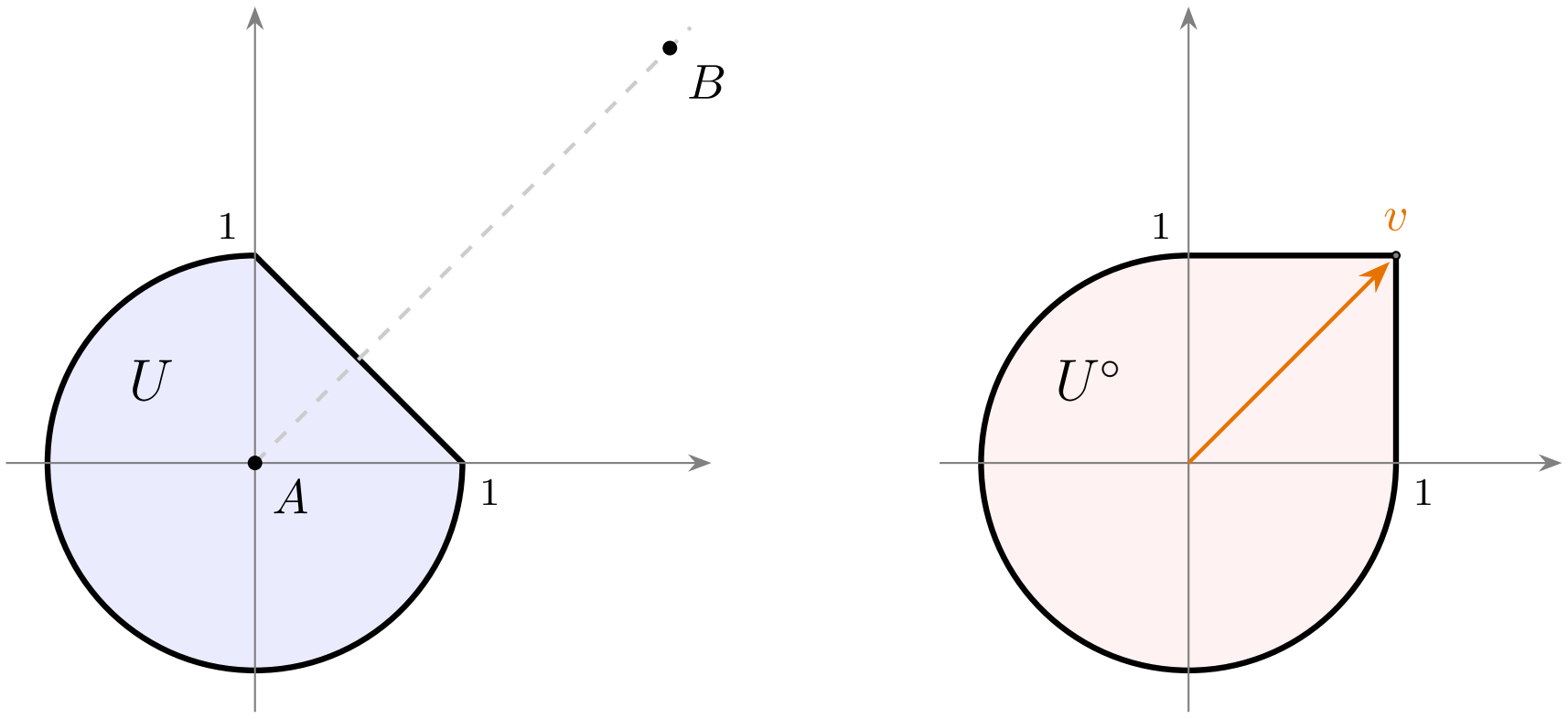

The polar set $U^\circ$ is the union of three quarters of the unit disk and of the square $[0,1]^2$ (see \Cref{fig:sail_1segment}). Being interested in finding the optimal control $u$ given by the first two equations in \eqref{eq:change_coord}, we note that simple geometric arguments give
\begin{equation}\label{eq:cUtsUt}
(\cos_U\theta,\sin_U\theta)=\begin{cases}
    (1-\theta,\ \theta)&\mbox{if }\theta\in[0,1],\\
    \big(\sin(1-\theta),\ \cos(1-\theta)\big)&\mbox{if }\theta\in[1,1+\frac{3\pi}{2}],
\end{cases}
\end{equation}
\begin{equation}\label{eq:cos_sin_polar}
(\cos_{U^\circ}\theta^\circ,\sin_{U^\circ}\theta^\circ)=\begin{cases}
    (1,\ \theta^\circ)&\mbox{if }\theta^\circ\in[0,1],\\
    (2-\theta^\circ,\ 1)&\mbox{if }\theta^\circ\in[1,2],\\
    \big(\sin(2-\theta^\circ),\ \cos(2-\theta^\circ)\big)&\mbox{if }\theta^\circ\in[2,2+\frac{3\pi}{2}],
\end{cases}
\end{equation}
while all Pythagorean correspondences $\theta\leftrightarrow\theta^\circ$
are of the form
\begin{equation}\label{eq:t<->o}
\theta(\theta^\circ)\in\begin{cases}
0&\mbox{if }\theta^\circ\in[0,1),\\
[0,1]&\mbox{if }\theta^\circ=1,\\
1&\mbox{if }\theta^\circ\in(1,2),\\
\theta^\circ-1&\mbox{if }\theta^\circ\in [2,2+\frac{3\pi}{2}].
\end{cases}
\end{equation}
Since $\theta^\circ$ is strictly decreasing, the value $\theta^\circ=1$ cannot persist, consistently with what we have already observed: singular regimes (in which $\theta$ may take any value in $(0,1)$) are not allowed.
Using \eqref{eq:t<->o}, we can also write the control in terms of $\theta^\circ$:
\begin{equation}\label{eq:u1u2polar}
u(\theta^\circ)=\begin{cases}
    (1,0)&\mbox{if }\theta^\circ\in[0,1),\\
    (0,1)&\mbox{if }\theta^\circ\in(1,2],\\
    \big(\sin(2-\theta^\circ),\ \cos(2-\theta^\circ)\big)&\mbox{if }\theta^\circ\in[2,2+\frac{3\pi}{2}],
\end{cases}
\end{equation}
while, by \eqref{eq:cos_sin_polar}, the polar ZNE \eqref{eq:PZNE_sail} turns out to be
\begin{equation}\label{eq:PZNE_nlex}
\dot\theta^\circ=-\delta q(\theta^\circ)\quad\mbox{ with }\quad
q(\theta^\circ):=\cos_{U^\circ}^2\theta^\circ+\sin^2_{U^\circ}\theta^\circ=\begin{cases}
    1+{\theta^\circ}^2&\mbox{if }\theta^\circ\in[0,1],\\
    1+(2-\theta^\circ)^2&\mbox{if }\theta^\circ\in[1,2],\\
    1&\mbox{if }\theta^\circ\in[2,2+\frac{3\pi}{2}].
    \end{cases}
\end{equation}

\smallskip
\noindent{\bf Optimal strategy.} By integration one can see that, if $\delta$ is small enough ($\delta\le\frac{\sqrt{5}-1}{4}$), there exists a unique initial value $\theta_0^\circ:=\overline{\theta_0^\circ}$ (modulo $2+3\pi/2$) such that the corresponding trajectory reaches the point $B=(2,2)$ in minimum time. Moreover, it turns out that $\overline{\theta_0^\circ}\in(1,2)$ and the corresponding optimal control is given by
\[
u(t)=\begin{cases}
     (0,1) &\mbox{if } t\in [0,t_1],\\
     (1,0) &\mbox{if } t\in (t_1, t_f],
\end{cases}
\qquad\mbox{with }\ t_1:=\frac{1}{\delta}\Big(\arctan(\overline{\theta_0^\circ}-2)+\frac{\pi}{4}\Big).
\]
The optimal control is bang-bang and the discontinuity time $t_1$ corresponds to a tack maneuver.
Actually, this result confirms the optimality (even in the non-convex case) of the close-hauled strategy that prescribes to take the left of the course and perform only one tack to reach the buoy $B$ in minimal time.

\smallskip
\noindent{\bf Computations.}
Let us now do the required computations by integrating the polar ZNE \eqref{eq:PZNE_nlex}. By separating variables we get $\F(\theta^\circ(t))=\F(\theta_0^\circ)-\delta t$, where $\theta_0^\circ:=\theta^\circ(0)$ is an unknown initial angle and
\begin{equation}\label{eq:Ft0circ}
\F(\theta^\circ):=\int_0^{\theta^\circ}\frac{ds}{q(s)}=\begin{cases}
    \arctan\theta^\circ&\mbox{if }\theta^\circ\in[0,1],\\
    \arctan(\theta^\circ-2)+\frac{\pi}{2}&\mbox{if }\theta^\circ\in[1,2],\\
    \theta^\circ-2+\frac{\pi}{2}&\mbox{if }\theta^\circ\in[2,2+\frac{3\pi}{2}],
    \end{cases}
\end{equation}
extended to $\R$ by $\F(\theta^\circ+2+\frac{3\pi}{2})=\F(\theta^\circ)+2\pi$. Being strictly increasing, $\F$ is invertible and
\begin{equation}\label{eq:t0circ}
\theta^\circ(t)=\F^{-1}(\F(\theta_0^\circ)-\delta t),\qquad\mbox{with}\quad
\F^{-1}(y)=\begin{cases}
    \tan y&\mbox{if }y\in[0,\frac{\pi}{4}],\\
    2+\tan(y-\frac{\pi}{2})&\mbox{if }y\in[\frac{\pi}{4},\frac{\pi}{2}],\\
    y+2-\frac{\pi}{2}&\mbox{if }y\in[\frac{\pi}{2},2\pi].
    \end{cases}
\end{equation}
Let us note that $\F(\theta^\circ)$ is the Euclidean  argument of the point $(\cos_{U^\circ}\theta^\circ,\sin_{U^\circ}\theta^\circ)\in\partial U^\circ$: thus \eqref{eq:t0circ} simply says that $h$ rotates clockwise with constant angular velocity $\delta$ (indeed, here $p$ is constant and $h=R(\delta t)^\top p$). 
Setting $y(t):=\F(\theta_0^\circ)-\delta t$ (modulo $2\pi$), by \eqref{eq:u1u2polar} and \eqref{eq:t0circ} the state equation $\dot x=R(\delta t)u$ writes
\begin{equation}\label{eq:x1dotNL}
\dot x(t)=\begin{cases}
R(\delta t)(1,0)=\big(\cos(\delta t),\ \sin(\delta t)\big)&\mbox{if }y(t)\in(0,\frac{\pi}{4}),\\
R(\delta t)(0,1)=\big(-\sin(\delta t),\ \cos(\delta t)\big)&\mbox{if }y(t)\in(\frac{\pi}{4},\frac{\pi}{2}),\\
R(\delta t)\big(\cos y(t),\ \sin y(t)\big)=\big(\cos\F(\theta_0^\circ),\ \sin\F(\theta_0^\circ)\big)&\mbox{if }y(t)\in(\frac{\pi}{2},2\pi).
\end{cases}
\end{equation}
Since $y$ is decreasing, along every trajectory the control cyclically takes the value $(0,1)$ for a time $\frac{\pi}{4\delta}$, the value $(1,0)$ for a time $\frac{\pi}{4\delta}$, and values on the circular arc of $\partial U$ for a time $\frac{3\pi}{2\delta}$ (the boat moving along a straight line); the trajectory starts in the first, second or third of these phases according to whether $\theta_0^\circ\in(1,2]$, $\theta_0^\circ\in(0,1]$ or $\theta_0^\circ\in(2,2+\frac{3\pi}{2}]$. Let us focus on the cases $\theta_0^\circ\in (1,2]$  and $\theta_0^\circ\in [0,1]$,   leaving to the reader to see that, in all other cases, the resulting trajectory is not optimal whenever $\delta\le\frac{\sqrt{5}-1}{4}$.

\

{\bf Case  $\boldsymbol{\theta_0^\circ\in(1,2]}$}. Setting $\alpha:=\arctan(\theta_0^\circ-2)+\frac{\pi}{4}\in(0,\frac{\pi}{4}]$ , so that $\F(\theta_0^\circ)=\alpha+\frac{\pi}{4}$, we have $u=(0,1)$ on $[0,\frac{\alpha}{\delta}]$ and $u=(1,0)$ on $I_1:=\big(\frac{\alpha}{\delta},\frac{\alpha}{\delta}+\frac{\pi}{4\delta}\big]$, and integrating \eqref{eq:x1dotNL} with $x(0)=0$ we get
\begin{equation}\label{eq:x1x2sail1}
x(t)=\frac{1}{\delta}\begin{cases}
\big(\cos(\delta t)-1,\ \sin(\delta t)\big)&\mbox{if }t\in[0,\frac{\alpha}{\delta}],\\
\big(\cos\alpha-1+\sin(\delta t)-\sin\alpha,\ \sin\alpha+\cos\alpha-\cos(\delta t)\big)&\mbox{if }t\in I_1.
\end{cases}
\end{equation}
Since $x_1\le0$ on $[0,\frac{\alpha}{\delta}]$, the target is not reached before the time $\frac{\alpha}{\delta}$. It is reached at a time $t_f\in I_1$ if and only if $x_1(t_f)=2=x_2(t_f)$, that is,
\begin{equation}\label{eq:sin(dtf)NL}
\sin(\delta{t_f})=2\delta+1-\cos\alpha+\sin\alpha=:g(\theta_0^\circ)
\quad\mbox{and}\quad
\cos(\delta t_f)=\sin\alpha+\cos\alpha-2\delta.
\end{equation}
By using the identities
$\sin(\arctan x+\frac{\pi}{4})=\frac{x+1}{\sqrt{2(1+x^2)}}$ and
$\cos(\arctan x+\frac{\pi}{4})=\frac{1-x}{\sqrt{2(1+x^2)}}$,
valid for every $x\in\R$, we find
\[
g(\theta_0^\circ)=2\delta+1+\frac{\sqrt2\,(\theta_0^\circ-2)}{\sqrt{1+(\theta_0^\circ-2)^2}},
\qquad
\sin\alpha+\cos\alpha=\frac{\sqrt2}{\sqrt{1+(\theta_0^\circ-2)^2}}.
\]
In the interval $(1,2)$ the function $g$ is increasing and takes values in $(2\delta,2\delta+1)$. Hence the first condition in \eqref{eq:sin(dtf)NL} requires $2\delta\le1$, that is, $\delta\le1/2$, and $\theta_0^\circ\le2-\frac{\sqrt2\delta}{\sqrt{1-2\delta^2}}$ (indeed, $g(\theta_0^\circ)=1$ iff $\theta_0^\circ=2-\frac{\sqrt2\delta}{\sqrt{1-2\delta^2}}$).
The two conditions in \eqref{eq:sin(dtf)NL} are compatible if and only if the squares of their right-hand sides sum up to $1$, which, after simplifications, reads
\[
(1+4\delta)\cos\alpha-\sin\alpha=1+2\delta+4\delta^2.
\]
For every $\delta\in(0,1/2]$ such equation has a unique solution in $[0,\frac{\pi}{4}]$, namely
\[
\overline{\alpha}=\arccos\Big(\frac{1+2\delta+4\delta^2}{\sqrt{1+(1+4\delta)^2}}\Big)-\arctan\Big(\frac{1}{1+4\delta}\Big),
\]
which corresponds to the unique solution in $[1,2]$
$$
\overline{\theta_0^\circ}=2+\tan\Big(\overline{\alpha}-\frac{\pi}{4}\Big)=2-
\frac{
(1+2\delta+4\delta^2)^2-8\delta^2
}{
4\delta(1+2\delta)
+(1+2\delta+4\delta^2)
\sqrt{\,1+4\delta+4\delta^2-16\delta^3-16\delta^4}}.
$$
This value of $\overline{\theta_0^\circ}$ does not exceed the upper bound $2-\frac{\sqrt2\delta}{\sqrt{1-2\delta^2}}$ for every $0<\delta\le1/2$. Note that we have $\overline{\theta_0^\circ}\to1$ as $\delta\to0$ (as expected), and also for $\delta=1/2$.
Thus, the corresponding trajectory reaches the target at time
$$
t_f=\frac{1}{\delta}\arccos\Big(\frac{\sqrt2}{\sqrt{1+(\overline{\theta_0^\circ}-2)^2}}-2\delta\Big),
$$
which belongs to the interval $I_1$, i.e.\ $\delta t_f\le\overline{\alpha}+\frac{\pi}{4}=\arctan(\overline{\theta_0^\circ}-2)+\frac{\pi}{2}$, if and only if $\delta\in(0,\frac{\sqrt{5}-1}{4}]$, as anticipated in the description of the optimal strategy.
Let us note that, for such $\delta$, the final time $t_f$ turns out to be smaller than $\frac{\pi}{2\delta}$ (this is useful, for instance, to prove the sub-optimality of the case $\theta_0^\circ\in[0,1]$).
The optimal trajectory for $\delta=1/5$ (hence $\overline{\theta_0^\circ}\simeq 1.343$ and $t_f\simeq 3.365$) is plotted in Figure \ref{fig:sail_1segment_opt} according to~\eqref{eq:x1x2sail1}.

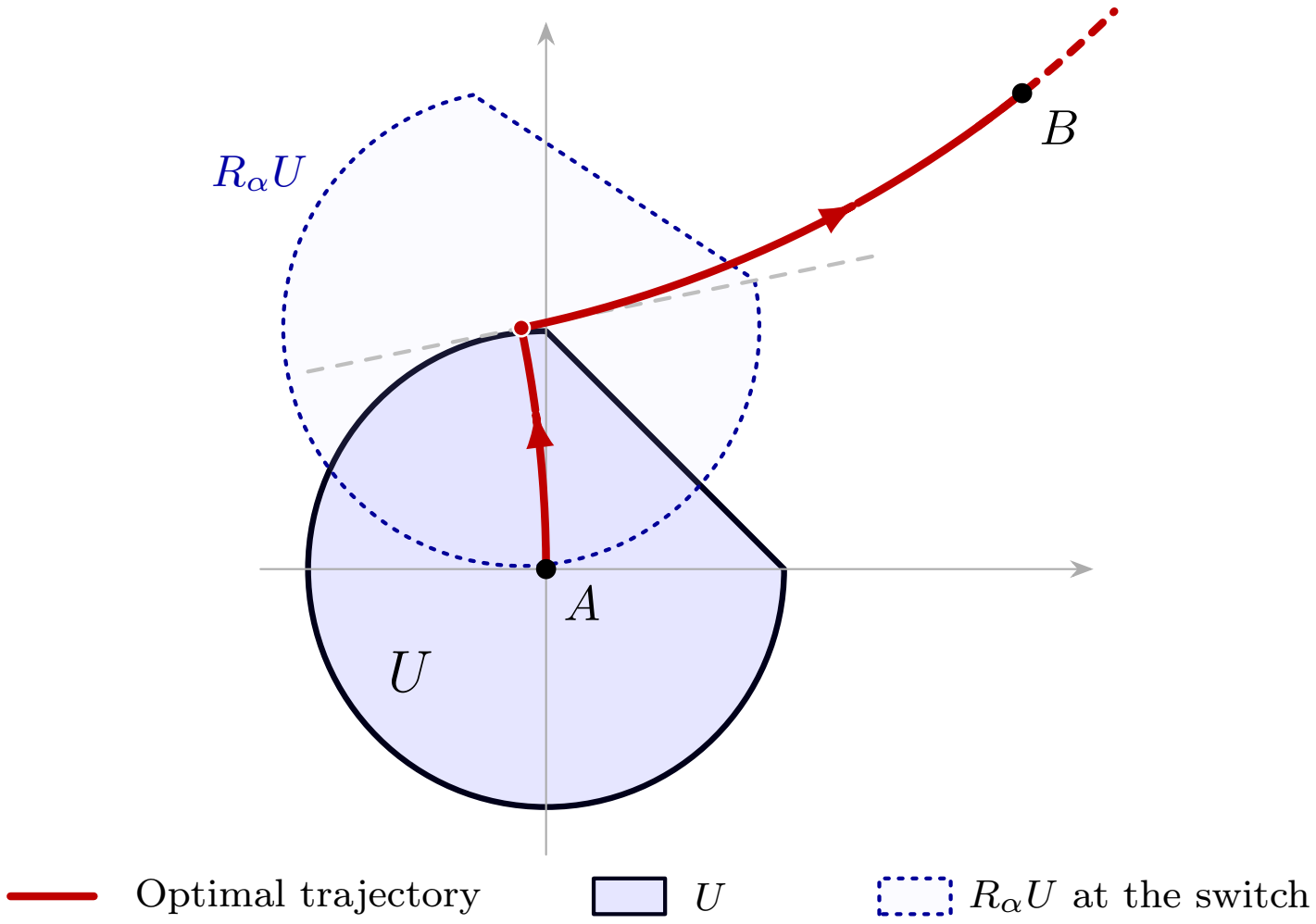
\begin{figure}[t!]
\centering
\begin{tikzpicture}[
    scale=1.7,
    >=Stealth,
    line cap=round,
    line join=round
]

\pgfmathsetmacro{\d}{0.2}
\pgfmathsetmacro{\th}{1.343}
\pgfmathsetmacro{\a}{
    rad(atan(\th-2)) + pi/4
}
\pgfmathsetmacro{\sfin}{
    rad(acos(
        sqrt(2)/sqrt(1+(\th-2)^2) - 2*\d
    ))
}
\pgfmathsetmacro{\sdraw}{1.08*\sfin}

\pgfmathsetmacro{\sx}{(cos(\a r)-1)/\d}
\pgfmathsetmacro{\sy}{sin(\a r)/\d}

\pgfmathsetmacro{\adeg}{\a*180/pi}

\filldraw[
    fill=blue!10,
    draw=blue!10!black,
    very thick
]
    (0,1)
    arc[start angle=90, end angle=360, radius=1]
    -- cycle;


\begin{scope}[
    shift={(\sx,\sy)},
    rotate=\adeg
]

    \filldraw[
        fill=blue!15,
        fill opacity=0.10,
        draw=blue!60!black,
        dotted,
        line width=0.8pt
    ]
        (0,1)
        arc[start angle=90, end angle=360, radius=1]
        -- cycle;

\end{scope}
\draw[gray!65, ->] (-1.2,0) -- (2.3,0);
\draw[gray!65, ->] (0,-1.2) -- (0,2.3);


\draw[dashed, gray!50, thick]
 (-1,0.83) -- (1.4,1.32);

\draw[
    red!75!black,
    line width=1.6pt,
    domain=0:\a-0.07,
    samples=40,
     >=latex,
    ->,
    shorten >=0pt,
    variable=\s
]
    plot (
        { (cos(\s r)-1)/\d },
        { sin(\s r)/\d }
    );

    \draw[
    red!75!black,
    line width=1.6pt,
    domain=\a-0.07:\a,
    samples=40,
    variable=\s
]
    plot (
        { (cos(\s r)-1)/\d },
        { sin(\s r)/\d }
    );

\draw[
    red!75!black,
    line width=1.6pt,
    domain=\a:\sdraw-0.22,
    samples=70,
    >=latex,
    ->,
    shorten >=0pt,
    variable=\s
]
    plot (
        {
            (cos(\a r)-1
            + sin(\s r)-sin(\a r))/\d
        },
        {
            (sin(\a r)-cos(\s r)+cos(\a r))/\d
        }
    );

    \draw[
    red!75!black,
    line width=1.6pt,
    domain=\sdraw-0.22:\sdraw-0.05,
    samples=70,
    variable=\s
]
    plot (
        {
            (cos(\a r)-1
            + sin(\s r)-sin(\a r))/\d
        },
        {
            (sin(\a r)-cos(\s r)+cos(\a r))/\d
        }
    );

    \draw[
    red!75!black,
    dashed,
    line width=1.6pt,
    domain=\sdraw-0.1: \sdraw+0.05,
    samples=10,
    variable=\s
]
    plot (
        {
            (cos(\a r)-1
            + sin(\s r)-sin(\a r))/\d
        },
        {
            (sin(\a r)-cos(\s r)+cos(\a r))/\d
        }
    );

\filldraw[
    fill=red!75!black,
    draw=white,
    line width=0.5pt
]
    (\sx,\sy) circle (1pt);

\fill[black] (0,0) circle (1.2pt);
\node[below right, font=\normalsize]
    at (0,0) {$A$};

\fill[black] (2,2) circle (1.2pt);
\node[below right, font=\normalsize]
    at (2,2) {$B$};

\node[
    font=\large,
]
    at (-0.57,-0.43) {$U$};

\node[
    font=\small,
    blue!65!black
]
    at ({\sx-1.1},{\sy+0.65})
    {$R_{\alpha}U$};

\begin{scope}[shift={(0,-1.45)}]
\draw[
        red!75!black,
        line width=1.6pt
    ]
        (-2.25,0.075) -- (-1.9,0.075);

    \node[
        anchor=west,
        font=\footnotesize
    ]
        at (-1.8,0.075)
        {Optimal trajectory};

    \filldraw[
      fill=blue!10,
    draw=blue!10!black,
        thick
    ]
        (0.2,0) rectangle (0.5,0.15);

    \node[
        anchor=west,
        font=\footnotesize
    ]
        at (0.55,0.075)
        {$U$};

  \filldraw[
      fill=blue!15,
        fill opacity=0.10,
    draw=  blue!60!black,
       dotted,
        thick
    ]
        (1.4,0) rectangle (1.7,0.15);

    \node[
        anchor=west,
        font=\footnotesize
    ]
        at (1.7,0.075)
        {$R_{\alpha}U$ at the switch};

\end{scope}

\end{tikzpicture}

\caption{ 
    Optimal trajectory under a counterclockwise rotation of
    the wind. The solid blue region represents the control set
    $U$ at the initial position. The dotted blue region represents
    the rotated control set $R_{\alpha}U$ translated to the
    switching point. The red curve is the optimal trajectory.
}
\label{fig:sail_1segment_opt}
\end{figure}

\

{\bf Case $\boldsymbol{\theta_0^\circ\in[0,1]}$} (that is expected to be sub-optimal).  
Let $\delta\in(0,1/2]$ and $b:=\F(\theta_0^\circ)=\arctan\theta_0^\circ\in[0,\frac{\pi}{4}]$. By \eqref{eq:x1dotNL}, the boat first moves with $u=(1,0)$ for $t\in[0,\frac{b}{\delta}]$, and then along a straight line with velocity $(\cos b,\sin b)=\frac{1}{\sqrt{1+{\theta_0^\circ}^2}}(1,\theta_0^\circ)$ for $t\in I_3:=\big(\frac{b}{\delta},\frac{b}{\delta}+\frac{3\pi}{2\delta}\big]$, so that
\[
x(t)=\begin{cases}
\frac{1}{\delta}\big(\sin(\delta t),\ 1-\cos(\delta t)\big)&\mbox{if }t\in[0,\frac{b}{\delta}],\\
\frac{1}{\delta}\big(\sin b,\ 1-\cos b\big)+\big(t-\frac{b}{\delta}\big)(\cos b,\ \sin b)&\mbox{if }t\in I_3.
\end{cases}
\]
On the first interval, $x_1=x_2$ would give $\tan\frac{\delta t}{2}=1$, i.e., $\delta t=\frac{\pi}{2}>b$: the target is not reached there. On $I_3$, the two conditions $x_1(t_f)=2=x_2(t_f)$ are compatible only if $2\delta(\sin b-\cos b)=1-\cos b$, that is,
\[
2\delta(\theta_0^\circ-1)=\sqrt{1+{\theta_0^\circ}^2}-1,
\]
which has no solutions $\theta_0^\circ\in[0,1]$, since the left-hand side is nonpositive, the right-hand side is nonnegative, and they do not vanish simultaneously. This implies that we should expand integrations to the subsequent interval, where $u=(0,1)$. By the way, the final time $t_f$ turns out to be greater than $\frac{3\pi}{2\delta}$, while for $\theta_0^\circ=\overline{\theta_0^\circ}\in(1,2)$ it is smaller than $\frac{\pi}{2\delta}$ for every $\delta \in (0,\frac{\sqrt{5}-1}{4}]$.
This concludes the proof of the sub-optimality for any choice of $\theta_0^\circ\in[0,1]$.

\end{example}

\section{Higher-order singularity  conditions in  the autonomous case}\label{sec:higher_order_singular}

In this section we assume that $f_0$, $f_1$ and $f_2$ do not depend on $t$; accordingly, when no ambiguity arises, we do not explicitly indicate  the time dependence of functions and vector fields. In this context, the conditions in Assumption~\ref{Assump:BasicVectorFields} simply read $f_0,f_1,f_2\in C^1(\R^2,\R^2)$ and $\det(F(x))\neq 0$ for all $x\in \R^2$.   In fact, for technical reasons, in this whole section we slightly strengthen the  aforementioned regularity assumption by requiring that $f_i\in C^2(\R^2,\R^2)$ for all $i\in \{0,1,2\}$.

This more structured setting allows us to push  further the singular-arc analysis begun in~\Cref{subsec:SingularGeneral} by deriving higher-order conditions.
First of all, we briefly recall the necessary condition for singular regimes given in Proposition~\ref{Prop:SingularRegimes}, valid in the general non-autonomous case. 
In the convex trigonometric parametric setting, it was obtained by directly imposing the constancy of $\tfrac{h}{r}$ in the polar Zermelo navigation equation~\eqref{eq:PZNEauto}. In the autonomous case analyzed in this section, since $\tfrac{h}{r}$ is constant along a singular arc, this condition can be differentiated further. This yields finer necessary conditions on the triples $(x,p,u)$, which restrict the admissible singular arcs more sharply than Proposition~\ref{Prop:SingularRegimes} alone. These conditions give further insight into the structure of optimal control-trajectory pairs in the singular case: in particular, they help to determine which singular arcs can actually occur in an optimal solution, and how they can be concatenated with regular arcs.

We first recall the classical notion of normality for Pontryagin extremals, which will play a role in what follows.

\begin{definition}[Normal and abnormal extremals]\label{def:normal_abnormal}
 A Pontryagin extremal
$(x,p,u)$ for $\Ocp$ is said to be \emph{normal} if it satisfies the conservation of the Hamiltonian \eqref{eq:CONSTANCYHAMILTONIAN} stated in Lemma~\ref{lem:PMP} with $p_0>0$. It is said to be \emph{abnormal} if it satisfies \eqref{eq:CONSTANCYHAMILTONIAN} with $p_0=0$.
\end{definition}

\begin{remark}\label{rem:normal_natural}
We note that the normal case can be regarded as the ``typical'' one, since, intuitively, it represents the case in which the running cost (i.e., the time spent along the trajectory) actually
enters the necessary conditions. Moreover, abnormal extremals are excluded if
$0\in\interior(f_0(x)+U_{F}(x))$ for all $x\in \R^2$, i.e., when the drift $f_0$ is small with respect to the admissible control action $U_F$ (see \Cref{rem:FU}). Indeed, by the maximum condition, this
implies
\[
p_0=
\inp{p}{f_0(x(t))+F(x(t))u(t)} =\sup_{u\in U}\inp{p}{f_0(x(t))+F(x(t))u}=\hspace{-0.15cm}\sup_{\widetilde u\in U_F(x(t))}\hspace{-0.1cm}\inp{p}{f_0(x(t))+\widetilde u}>0
\quad\forall \,p\in \R^2\setminus\{0\}.
\]

\end{remark}
We now introduce some further notation.
Given  vector fields $f_i:\R^2\to\R^2$, $i\in\{0,1,2\}$,  we recall we defined $h_i:\R^2\times \R^2\to \R$  by 
\[
h_i(x,p):=\inp{p}{f_i(x)},\qquad \forall\, i\in\{0,1,2\}.
\]
We extend this convention by introducing the functions
$h_{ij},\,h_{ijk}:\R^2\times \R^2\to\R$ defined by
\begin{equation}\label{eq:HighOrderH}
\begin{aligned}
h_{ij}(x,p)&:=\inp{p}{[f_i,f_j](x)}, && \forall\,i,j\in\{0,1,2\},\\
h_{ijk}(x,p)&:=\inp{p}{[f_i,[f_j,f_k]](x)},\;\; &&\forall\,i,j,k\in\{0,1,2\}.
\end{aligned}
\end{equation}
When it is clear from the context along which state-adjoint state trajectory such vector fields are evaluated, we do not explicitly indicate the $(x,p)$ dependence.

The following statement will be useful in the sequel.
\begin{lemma}\label{lem:HighOrderDer}
Consider any Pontryagin extremal $(x,p,u):[0,t_f]\to \R^2\times \R^2\times \R^2$ for problem~$\Ocp$. We have
\begin{equation}\label{eq:DerivativesofMixedH}
\begin{cases}
\dot h_{01}=h_{001}+h_{101}u_1+h_{201}u_2,\\
\dot h_{02}=h_{002}+h_{102}u_1+h_{202}u_2,\\
\dot h_{12}=h_{012}+h_{112}u_1+h_{212}u_2,
\end{cases}
\end{equation}
almost everywhere in $[0,t_f]$.
\end{lemma}
In the statement the function $\dot h$ denotes the total time derivative as in  Section~\ref{sec:PZNE} (see also equation \eqref{eq:total_der}). 
\begin{proof}
The proof directly follows by applying~\eqref{eq:total_der} and using the notation~\eqref{eq:HighOrderH}.
We have
\[
\begin{aligned}
\dot h_{01}&=\{h_{01},H\}=\{h_{01},h_0+u_1h_1+u_2h_2\}=\{h_{01},h_0\}+u_1\{h_{01},h_1\}+u_2\{h_{01},h_2\}.
\end{aligned}
\]
For the sake of conciseness, we develop only the first term:
\[
\begin{aligned}
\{h_{01},h_0\}&=\{\inp{p}{[f_0,f_1]},\,\inp{p}{f_0}\}=p^\top (\nabla_x [f_0,f_1])f_0-p^\top \nabla_x f_0\, [f_0,f_1]=\inp{p}{[f_0,[f_0,f_1]]}=h_{001}.
\end{aligned}
\]
The other terms are computed similarly, up to a permutation of the indices, and are therefore omitted.
\end{proof}

With this convention and the preceding result in place, we can now state the main theorem of this section. Its proof is postponed until after some remarks and examples, which provide further insight into the statement.

\begin{theorem}[Singular regimes: higher-order conditions]\label{Thm:HigOrderSingular}
     Consider a Pontryagin extremal $(x,p,u):[0,t_f]\to \R^2\times \R^2\times \R^2$  for problem~$\Ocp$ and suppose  $I\subseteq (0,t_f)$ is  a singular regime. Then, there exists an exposed point $v=(\alpha,\beta)$ of $U^\circ$ lying on the normal to a one-dimensional exposed face of $U$ such that the following conditions hold almost everywhere in $I$:
\begin{subequations}\label{eq:COndensedconditions}
\begin{align}
& \alpha u_1+\beta u_2-1=0 \quad\text{and}\quad u\in \partial U, \label{eq:COnd-a}\\
& \alpha h_2-\beta h_1=0, \label{eq:COnd-b}\\
& \alpha h_{02}-\beta h_{01}+h_{12}=0, \label{eq:COnd-c}\\
& (\alpha h_{002}-\beta h_{001}+h_{012})+(\alpha h_{102}-\beta h_{101}+h_{112})\,u_1+(\alpha h_{202}-\beta h_{201}+h_{212})\,u_2=0. \label{eq:COnd-d}
\end{align}
\end{subequations}
 Suppose, moreover, that $(x,u)$ is a time-optimal pair for~$\Ocp$, that the
extremal $(x,p,u)$ is \emph{normal} and that, on a nonempty open subinterval $J\subseteq I$ the control $u$ takes
values a.e.\ in the relative interior of the one-dimensional exposed face of $U$ normal to $v$. Then, the following \emph{Legendre-Clebsch} condition
\begin{equation}\label{eq:LegendreClebschcondition2}
\alpha^2h_{202}-\alpha\beta(h_{102}+h_{201})+ \beta^2 h_{101}+\alpha h_{212}-\beta h_{112}\geq 0
\end{equation}
holds almost everywhere in $J$.
\end{theorem}
\begin{remark}[Interpretation]
Let us regard $(x,p,u)\in\R^{2}\times\R^2
\times U\subset \R^{6}$ (evaluated at a certain $t\in [0,t_f]$), as a point in the
state--costate--control space. For a fixed vector
$v=(\alpha,\beta)$ as in~\Cref{Thm:HigOrderSingular}, the four conditions in~\eqref{eq:COndensedconditions} can be interpreted as four scalar
constraints on this six-dimensional space, and they admit the following interpretation:
\begin{enumerate}[leftmargin=*]
    \item \textit{~\eqref{eq:COnd-a}: geometric condition:} the control $u$ lies on the   one-dimensional exposed face of $U$   normal to $v$;
    \item \textit{~\eqref{eq:COnd-b}: first-order singularity condition:} the vector $h=F^\top p$ is collinear with $v$;
    \item \textit{~\eqref{eq:COnd-c}: Lie-bracket compatibility condition:} a
   necessary condition involving the Lie brackets of
    the system vector fields, but not explicitly depending on $u$;
    \item \textit{~\eqref{eq:COnd-d}: second-order compatibility condition:} an
    additional necessary condition involving the state, adjoint state and control variables.
\end{enumerate}
Setting
\[
\begin{aligned}
\mathcal{S}_{\alpha,\beta}
:=\big\{(x,p,u)\in \R^{2}\times\R^2
\times U\;\vert\;~\eqref{eq:COndensedconditions} \text{ holds}
\big\},
\end{aligned}
\]
conditions~\eqref{eq:COndensedconditions} in \Cref{Thm:HigOrderSingular} imply that, along a singular regime,
the Pontryagin extremal $(x(t),p(t),u(t))$ belongs to $\mathcal{S}_{\alpha,\beta}$ for almost every
$t$ in the corresponding interval $I$.

Yet another interpretation of such conditions is described below, using the parametrization in~\eqref{eq:change_coord}, i.e., $u=\big(\cos_U(\theta),\sin_U(\theta)\big)$ and  $h/r=\big(\cos_{U^\circ}(\theta^\circ),\sin_{U^\circ}(\theta^\circ)\big)$: 
\begin{enumerate}[leftmargin=*]
    \item \textit{(parametric) geometric condition:} in this context, this simply reads $\theta\leftrightarrow \theta^\circ$,  that is, $\theta$ and $\theta^\circ$ satisfy the generalized Pythagorean identity in~\eqref{eq:main_trig}, or, equivalently, the corresponding vectors are polar conjugate in $\partial U$ and $\partial U^\circ$; 
    \item \textit{(parametric) first-order singularity condition:} the adjoint state angle   $\theta^\circ$ is  constant in $I$, and it corresponds to an exposed point of $U^\circ$ collinear with $v$;
    \item \textit{(parametric) Lie-bracket compatibility condition:} a
   necessary condition in $(x,\theta^\circ)$  involving the Lie brackets of
    the system vector fields; this is obtained by setting $\dot \theta^\circ=0$ in~\eqref{eq:PZNEauto};
    \item \textit{(parametric) second-order compatibility condition:} an
    additional necessary condition involving $(x,\theta,\theta^\circ)$. 
\end{enumerate}
We note that the first of these constraints is not explicit, but it is instead
imposed as a set-valued relation ($\theta \leftrightarrow \theta^\circ$). This relation is genuinely multi-valued in this
case since, as discussed above, several values of $\theta$ (the ones corresponding to the parametrization of the aforementioned exposed 1-d face of $U$) correspond to the same
$\theta^\circ$.
We can
define the set
\[
\begin{aligned}
\mathcal{S}^{par}_{\alpha,\beta}
:=\big\{(x,\theta^\circ,\theta)\in \R^{2}\times [0, 2\mathbb{S}(U^\circ)] \times [0,2\mathbb{S}(U)]\;:\;~\eqref{eq:COndensedconditions} \text{ holds}
\big\},
\end{aligned}
\]
in other words, $\mathcal{S}^{par}_{\alpha,\beta}$ can be seen as the parametric version (in the chosen parametrization) of the aforementioned set $\mathcal{S}_{\alpha,\beta}$, or as a ``nonlinear representation''   of it.
\Cref{Thm:HigOrderSingular} therefore yields, in the present setting, that every singular
regime $I$ is such that $(x(t),\theta^\circ(t),\theta(t))\in\mathcal{S}^{par}_{\alpha,\beta}$
for almost every $t\in I$.

The additional inequality condition in~\eqref{eq:LegendreClebschcondition2} has the following interpretation (for simplicity provided only in the non-parametric case):
\begin{enumerate}[leftmargin=*, start=5]
\item \textit{\eqref{eq:LegendreClebschcondition2}: Legendre-Clebsch (inequality) condition:} it is obtained by applying the classical Legendre-Clebsch condition to the single-input \emph{reduced system} $\dot x=g_0(x)+g_1(x)w$, $w\in[0,1]$, obtained by restricting the control to the one-dimensional exposed face of $U$ normal to $v$. This reduction is defined formally in the proof of \Cref{Thm:HigOrderSingular}, at the end of the current section. In contrast with the four equality constraints above, it is an \emph{inequality constraint}, which only applies on the open subinterval $J\subseteq I$ where the control takes values in the relative interior of the face, i.e., where $w(t)\in(0,1)$ for the reduced system. Moreover, unlike the previous conditions, which hold for any Pontryagin extremal, this one is a genuine second-order necessary condition for optimality: it requires the pair $(x,u)$ to be optimal, and it holds for  a corresponding \emph{normal} Pontryagin extremal. In the aforementioned reduced system, such condition reads simply as
\begin{equation*}
\langle p,[g_1,[g_0,g_1]]\rangle\ge 0\quad\text{a.e. in } J .
\end{equation*}
On $J\subseteq I$ it must be checked together with~\eqref{eq:COndensedconditions}: it further restricts the set $\mathcal{S}_{\alpha,\beta}$ (or, equivalently, $\mathcal{S}^{par}_{\alpha,\beta}$)
to which any Pontryagin extremal associated to an optimal pair must belong for almost every $t\in J$. Note that this condition does not involve $u$ explicitly.
\end{enumerate}
It is worth stressing that these relations do not, by themselves,
establish that the aforementioned set is a smooth
manifold or determine its dimension. Such conclusions would
require additional regularity and independence assumptions on
the defining constraints, and such direction is not further explored in the current manuscript.
\end{remark}

\begin{remark}[Conditions of order beyond the second]\label{rem:HigherOrder}
Under stronger regularity assumptions, namely $f_i\in C^k(\R^2,\R^2)$ for some $k>2$ (or, for simplicity, $C^\infty$), the same mechanism used to obtain~\eqref{eq:COndensedconditions} can in principle be iterated. Indeed, in a singular regime $I$ the conditions~\eqref{eq:COnd-b}--\eqref{eq:COnd-d} hold identically on $I$, so they can be differentiated further with respect to time. Each additional differentiation is performed through the Poisson bracket with $H=h_0+u_1h_1+u_2h_2$, exactly as in the proof of \Cref{lem:HighOrderDer}, and produces a new necessary condition involving the functions $h_{i_1\cdots i_m}(x,p):=\inp{p}{[f_{i_1},[f_{i_2},[\dots,[f_{i_{m-1}},f_{i_m}]\dots]]](x)}$ of higher order.
All these conditions may be obtained straightforwardly with the same proof techniques used for \Cref{Thm:HigOrderSingular}. For the sake of readability, this direction is not explored further in the present manuscript.
\end{remark}

Before proceeding to the proof of Theorem~\ref{Thm:HigOrderSingular}, we present a few theoretically motivated examples.

\begin{example}[Singular regime with feedback control]\label{ex:non_stupid}
Consider the problem of steering the system $\dot x=f_0(x)+u_1f_1(x)+u_2f_2(x)$ from $A=(0,0)$ to $B=(1,0)$ in minimum time, with $U=[-1,1]^2$ and
\[
f_0(x)=\begin{pmatrix}-{x_2^2}/{2}\\0\end{pmatrix},\qquad
f_1(x)=\begin{pmatrix}1\\ \varepsilon x_1\end{pmatrix},\qquad
f_2(x)=\begin{pmatrix}0\\1\end{pmatrix},\qquad 0<\varepsilon<1.
\]
The idea behind this example is that any vertical displacement from the horizontal axis penalizes the horizontal velocity through the term $-{x_2^2}/{2}$. Intuitively, one therefore expects the optimal trajectory to lie on this axis.  Let us now perform the formal analysis.

Since $\inp{f_0(x)+u_1f_1(x)+u_2f_2}{e_1}=u_1-{x_2^2}/{2}\le 1$ for all $x\in\R^2$ and $u\in U$, the horizontal distance between $A$ and $B$ cannot be covered in time less than $1$.
Reachability in such time requires $x_2\equiv0$ and $u_1\equiv1$, and $\dot x_2=\varepsilon x_1u_1+u_2=0$ then forces $u_2=-\varepsilon x_1$. We thus expect the optimal pair to be
\[
 x^\ast(t)=(t,0),\qquad u^\ast(t)=(1,\,-\varepsilon t),\;\;\text{ with } t_f=1 .
\]
Let us see that the conditions in~\Cref{Thm:HigOrderSingular}, with $v=e_1=(1,0)$ ($\alpha=1$, $\beta=0$), determine this pair without using the intuition. Computing, we get
\[
[f_0,f_1]=\begin{pmatrix}\varepsilon x_1x_2\\ -\varepsilon{x_2^2}/{2}\end{pmatrix},\qquad
[f_0,f_2]=\begin{pmatrix}x_2\\0\end{pmatrix},\qquad [f_1,f_2]=0,
\]
and therefore
\[
h_1=p_1+\varepsilon x_1\,p_2,\;\; h_2=p_2,\quad h_{01}=\varepsilon x_1x_2\,p_1-\varepsilon\tfrac{x_2^2}{2}p_2,\quad  h_{02}=x_2p_1,\quad h_{12}=0 .
\]
Moreover, $h_{102}=\varepsilon x_1p_1-\varepsilon x_2p_2$ and $h_{202}=p_1$, while $h_{002}$, $h_{012}$, $h_{112}$, $h_{212}$ all vanish.
Hence, the four conditions~\eqref{eq:COndensedconditions} reduce to
\begin{equation}
\begin{cases}
&u_1=1,\\ &p_2=0,\\ &x_2\,p_1=0,\\ &p_1\,(\varepsilon x_1u_1+u_2)=0,
\end{cases}
\end{equation}
almost everywhere on any singular arc $I$.
Since $p\neq0$ and $p_2=0$, we have $p_1\neq0$. Thus, the third equation gives $x_2=0$ on~$I$, while the fourth gives $u_2=-\varepsilon x_1$, i.e.,\ the singular control can  be written as a feedback map:
\[
u(t)=\Phi(x(t))=\big(
1,
-\varepsilon x_1(t)\big).
\]
A posteriori, one can see that this singular candidate is the global optimum when the singular regime is global, i.e., when $I=(0,t_f)$. Indeed, $\dot x_1=u_1=1$ gives $x_1(t)=t$, so $t_f=1$ and $u_2(t)=-\varepsilon t\in(-1,0]$, which is interior to $[-1,1]$ since $\varepsilon<1$. The adjoint equations $\dot p_1=-\varepsilon u_1p_2=0$ and $\dot p_2=x_2p_1=0$ are consistent with $p\equiv(p_1,0)$, $p_1\ne0$ constant. By the lower bound above, this candidate is globally optimal, and it is unique.

We finally note that such optimal singular control $u^\ast(t)=(1,-\varepsilon t)$ in $[0,t_f]=[0,1]$ actually lies in the relative interior of the one-dimensional exposed face of $U$ given by the vertices $(1,1)$ and $(1,-1)$, for all $t\in [0,1]$. Moreover, given any $p_1>0$ (and $p_2=0$, as stated above), we have that $(x^\ast,p,u^\ast)$ is a \emph{normal} Pontryagin extremal. Thus, necessarily, it has to satisfy the additional condition~\eqref{eq:LegendreClebschcondition2}, which in this case ($\alpha=1$, $\beta=0$) simply reads
\[
h_{202}+ h_{212}=p_1\geq 0
\]
which clearly holds for the considered extremal. 
Such inequality  was clearly not necessary, in this example, to determine/give information on the optimal control, which was found only using the conditions in~\eqref{eq:COndensedconditions}. 
 
To conclude the example, we note that the unique optimal control $u^*(t)=(1,-\varepsilon t)$ takes values in the relative interior of the face $\{1\}\times[-1,1]$, so that $u^*(t)\notin\operatorname{ext}(U)$ for every $t\in[0,1]$. Consequently, the optimal control of $\mathcal P_U$ is not admissible for $\mathcal P_V$ when, for instance, $V=\operatorname{ext}(U)$ is the set of the four vertices of $U$, although $\operatorname{co}(V)=U$. This shows that the conclusion of Remark~3.6(1) may fail when singular regimes occur.
\end{example}

\begin{figure}[!t]
  \centering
  \def\LCwidth{0.5\textwidth}   
  \resizebox{\LCwidth}{!}{%
  \begin{tikzpicture}[scale=3.2, >={Stealth[length=2.2mm]}]
    \def\eps{0.5}   
    \def\s{0.3}     
    \def\dist{1.8}  
    \newcommand{\parU}[4]{%
      \pgfmathsetmacro{\cx}{#1+#3}
      \pgfmathsetmacro{\sh}{\eps*#1/\dist}
      \draw[#4] (\cx+\s,#2+\s*\sh+\s) -- (\cx+\s,#2+\s*\sh-\s)
                   -- (\cx-\s,#2-\s*\sh-\s) -- (\cx-\s,#2-\s*\sh+\s) -- cycle;
    }

    \draw[gray!50,->] (-0.8,0) -- (\dist+0.6,0) node[right,black] {$x_1$};
    \draw[gray!40,->] (0,-1.05) -- (0,1.1) node[above,black] {$x_2$};
    \foreach \y in {-1,1}
      \node[left,black,font=\scriptsize] at (-0.1,\y) {$\y$};

    \parU{0}{0}{0}{thick,black,fill=red!5}
    \fill (0,0) circle (0.6pt);
    \node[font=\normalsize,above left] at (-0.1,0.1) {$U$};

    \draw[ultra thick,green!50!black] (0,-1)--(0,1) node[right] {$A$};
    \draw[ultra thick,orange!85!black] (\dist,-1)--(\dist,1) node[right] {$B$};

    \pgfmathsetmacro{\xq}{0.75*\dist}
    \parU{\xq}{0}{0}{dashed,thick,black,fill=red!5}

    \pgfmathsetmacro{\xl}{-0.25}
    \pgfmathsetmacro{\xr}{\dist+0.25}
    \pgfmathsetmacro{\xmid}{(\xl+\xr)/2}
    \foreach \x in {\xl,\xmid+0.15,\xr+0.3}{
      \foreach \y in {-0.95,-0.65,-0.35,0.35,0.65,0.95}{
        \pgfmathsetmacro{\ph}{-(\y*\y)*exp(-(\y*\y))}
        \draw[blue!70,->,thick] (\x,\y) -- ++(\ph,0);
      }
    }
    \node[blue!70!black,font=\small,anchor=west] at (\dist+0.35,1.2) {$f_0$};

    \draw[gray!30] (-0.8,0) -- (0.6,0);

    \draw[red!80!black,very thick,->] (0,0) -- (\dist,0);
    \fill (0.75*\dist,0) circle (0.4pt);
    \node[red!80!black,below] at (0.39*\dist,-0.04) {$x^\ast(t)=(t,0)$};
  \end{tikzpicture}%
  }
  \caption{Illustration of Example~\ref{ex:LC-selects}. 
  Blue arrows represent the drift $f_0(x)=(\varphi(x_2),0)$. The black shapes are the sets of admissible velocities $f_0(x)+f_1(x)u_1+f_2(x)u_2$, with $u\in U$ (scaled down for readability).}
  \label{fig:LC-selects}
\end{figure}
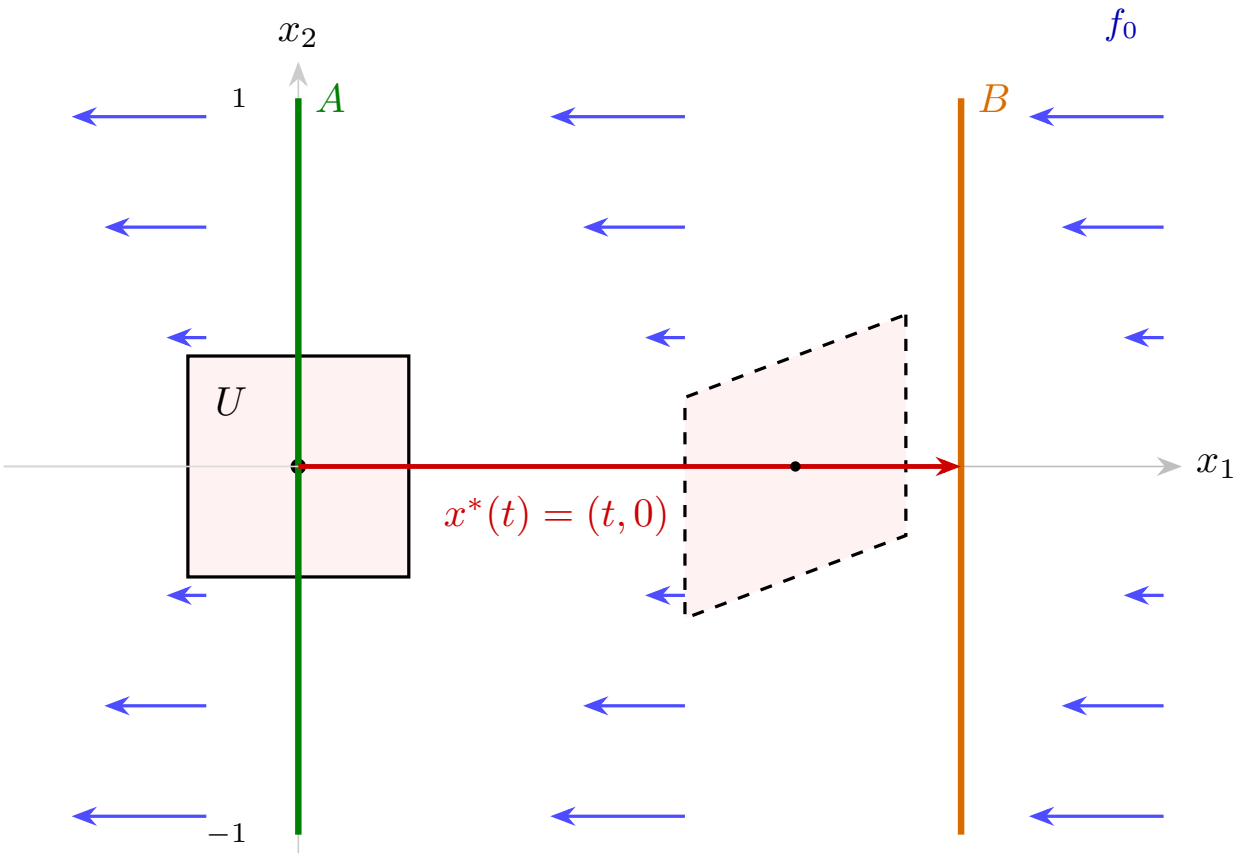

In the following example, obtained by slightly modifying the previous one, we show how in certain situations the additional condition~\eqref{eq:LegendreClebschcondition2} is necessary to select the proper singular candidates.
\begin{example}[Legendre-Clebsch selects the global optimum]
\label{ex:LC-selects}
Given the setting of Example~\ref{ex:non_stupid}, we consider the same control set
$U=[-1,1]^2$ and the same vector fields $f_1$, $f_2$, but with a different drift
\[
f_0(x)=\begin{pmatrix}\varphi(x_2)\\0\end{pmatrix},
\qquad\text{with }\;\; \varphi(x_2):=-x_2^2e^{-x_2^2},
\]
and different initial and target sets, namely
$A=\{0\}\times [-1,1]$ and $B=\{1\}\times [-1,1]$.
 Note that $\varphi(x_2)\le 0$ for all $x_2\in \R$ and $\varphi(x_2)=0$ if and only if $x_2=0$.
The nonpositivity of $\varphi$ again implies that the value  $1$ is a lower bound for the optimal time: indeed
 \[
\inp{e_1}{f_0(x)+f_1(x)u_1+f_2(x)u_2}=\varphi(x_2)+u_1\leq u_1\leq 1
 \]
 and thus the horizontal distance between $A$ and $B$ cannot be covered in less than $1$ unit of time, as in Example~\ref{ex:non_stupid}.
 We set, for notational convenience, $\psi:=\varphi'$, so that
\[
\psi(x_2)=\varphi'(x_2)=-2x_2(1-x_2^2)e^{-x_2^2},\qquad
\psi'(x_2)=\varphi''(x_2)=2(-1+5x_2^2-2x_2^4)e^{-x_2^2}.
\]
We consider the conditions for singular regimes associated with the polar direction $v=e_1=(1,0)$. Let us suppose that $I$ is a singular regime associated with such vector, and let us specialize the conditions in~\eqref{eq:COndensedconditions}.
First, we compute the relevant quantities. 
Since $\nabla f_0=\begin{pmatrix}0&\psi\\0&0\end{pmatrix}$, $\nabla f_1=\begin{pmatrix}0&0\\ \varepsilon&0\end{pmatrix}$ and $\nabla f_2=0$, we get
\[
[f_0,f_1]=\begin{pmatrix}-\varepsilon x_1\psi\\ \varepsilon\varphi\end{pmatrix},\qquad
[f_0,f_2]=\begin{pmatrix}-\psi\\0\end{pmatrix},\qquad
[f_1,f_2]=0,
\]
and then
\[
[f_0,[f_0,f_2]]=0,\qquad
[f_1,[f_0,f_2]]=\begin{pmatrix}-\varepsilon x_1\psi'\\ \varepsilon\psi\end{pmatrix},\qquad
[f_2,[f_0,f_2]]=\begin{pmatrix}-\psi'\\0\end{pmatrix}.
\]
Therefore
\begin{align*}
&h_0=p_1\varphi, \quad h_1=p_1+\varepsilon x_1p_2, \quad h_2=p_2,\\
&h_{01}=-\varepsilon x_1\psi\,p_1+\varepsilon\varphi\,p_2, \quad h_{02}=-\psi\,p_1, \quad h_{12}=0,\\
 &h_{102}=-\varepsilon x_1\psi'\,p_1+\varepsilon\psi\,p_2,\quad h_{202}=-\psi'\,p_1,\;\;h_{002}=h_{012}=h_{112}=h_{212}=0 .
\end{align*}
Along a singular regime $I$  corresponding to $v=(1,0)$ (i.e., $\alpha=1$, $\beta=0$) the conditions in~\eqref{eq:COndensedconditions} read as follows.
\begin{enumerate}
\item $u_1=1$ and $u_2\in [-1,1]$.
\item $\alpha h_2-\beta h_1=h_2=p_2=0$.
\item $\alpha h_{02}-\beta h_{01}+h_{12}=h_{02}=-\psi(x_2)\,p_1=0$.\\ Since by nondegeneracy $p\neq0$ and from the previous equation we have $p_2=0$, then  $p_1\ne0$.  Hence $\psi(x_2)=-2x_2(1-x_2^2)e^{-x_2^2}=0$, i.e.\ 
\[
x_2\in\{0,1,-1\} \;\;\text{a.e. in } I.
\]
Since $x$ is continuous, $x_2$ is thus constant in $I$, and we have $3$ possibilities:
\begin{equation}\label{Eq:Alternative}
x_2(t)\equiv 0\;\;\;\text{ or }\;\;\;x_2(t)\equiv 1\;\;\;\text{ or }\;\;\;x_2(t)\equiv -1.
\end{equation}
\item The last condition in~\eqref{eq:COndensedconditions} reduces to $h_{102}u_1+h_{202}u_2=0$, that is,
\[
-p_1\,\psi'(x_2)\bigl(\varepsilon x_1u_1+u_2\bigr)=0 .
\]
Since we already stated that $p_1\neq 0$, $\psi'(x_2)\neq0$ for $x_2\in\{0,1,-1\}$, and from the first conditions we have $u_1=1$, simplifying we get 
\[u_2(t)=-\varepsilon x_1(t)\; \text{ a.e. in } I.
\]
\end{enumerate}
Summarizing, such conditions  admit only  \emph{three} candidates: $x_2\equiv c$ with $c\in\{0,1,-1\}$, and then $\dot x_1=1+\varphi(c)$, which implies $x_1(t)=(1+\varphi(c))t\leq t$  for all $t\in \R_+$. This in turn implies that, since  $u(t)=(1,-\varepsilon x_1(t))$, we have $|u_2(t)|\le\varepsilon<1$  for every $t\in I$, so $u$ lies in the relative interior of the exposed face $\llbracket (1,1), (1,-1)\,\rrbracket$ of $U$, as required in the second part of Theorem~\ref{Thm:HigOrderSingular}. Moreover, the maximum condition gives $h=(p_1,0)=r\,e_1$ with $r>0$, hence
$p_1>0$, and the conservation of the Hamiltonian
$p_1\big(1+\varphi(c)\big)=p_0$ implies $p_0>0$, since $1+\varphi(c)>0$ for all $c\in\{0,1,-1\}$.
The three extremals are thus all \emph{normal} and, along optimal trajectories, we can
check the necessary condition for optimality given by~\eqref{eq:LegendreClebschcondition2}, which in this case reads
\begin{equation}\label{eq:LegendreEXAMPLE}
\alpha^2h_{202}+\alpha h_{212}=h_{202}=-p_1\varphi''(x_2)\geq 0. 
\end{equation}
Recalling that we have only three options for the (constant) value of $x_2$ (i.e., either $0$, $1$ or $-1$), we compute 
\[
\varphi''(0)=-2,\;\;\text{ while } \varphi''(1)= \varphi''(-1)=\frac{4}{e}.
\]
Since $p_1>0$, condition~\eqref{eq:LegendreEXAMPLE} requires
$\varphi''(c)\leq0$. Hence, the candidates $x_2\equiv1$ and $x_2\equiv-1$ cannot
be part of a time-optimal pair.
Summarizing, along any singular regime $I$ (associated with $v=e_1$) of a
time-optimal pair, we must have
\[
u^\ast(t)=(1,-\varepsilon x_1(t)),\;\; p(t)=(p_1,0)\mbox{ with }p_1>0,\;\;\text{and}\;\; x_2(t)=0
\]
a.e. in $I$.
It can be seen that such (candidate) regime, if applied globally, (i.e., for all $t\in \R_+$),  induces the state trajectory given by $x^{u^\ast}(t)=(t,0)$, connecting $A$ and $B$ in $1$ unit of time.
Since we have proven that~$1$ is a lower bound for the optimal time, the candidate above is the unique global optimum. See Figure~\ref{fig:LC-selects} for a graphical representation.
\end{example}

We conclude this section with the proof of
Theorem~\ref{Thm:HigOrderSingular}.

\begin{proof}[{\bf Proof of Theorem~\ref{Thm:HigOrderSingular}}] Under our assumptions, Proposition~\ref{Prop:SingularRegimes} guarantees the existence of a vector $v=(\alpha,\beta)$ such that $v=\frac{h}{r}=\frac{F^\top p}{r}$ on $I$, with $r>0$ by item~1 of Remark~\ref{rem:PMPconsequences}. 
We now show, step by step, that the conditions in~\eqref{eq:COndensedconditions} are also satisfied.

\medskip

\emph{Condition~\eqref{eq:COnd-a}.} This is  simply the componentwise version of~\eqref{Eq:ControlOnSegment}.

\medskip

\emph{Condition~\eqref{eq:COnd-b}.} Since $(h_1,h_2)=h=rv=r(\alpha, \beta)$, then 
$\alpha h_2-\beta h_1=0$ in  $I$.

\medskip

\emph{Condition~\eqref{eq:COnd-c}.} We substitute $v=F^\top p/r$ into the necessary condition~\eqref{eq:NecessaryCondition} of \Cref{Prop:SingularRegimes}. Using $F^{-\top}F^\top=\mathrm{Id}_2$ and $F=(f_1,f_2)$, we obtain
\[
\begin{aligned}
0&=\frac{1}{r}\Big(p^\top FF^{-1} ([f_0,F] )J\begin{pmatrix}\alpha\\\beta\end{pmatrix} +[f_1,f_2]^\top F^{-\top}F^\top p\Big)\\
&=\frac{1}{r}\Big(p^\top([f_0,f_1], [f_0,f_2])\begin{pmatrix}-\beta \\\alpha\end{pmatrix} +p^\top[f_1,f_2]\Big)\\
&=\frac{1}{r}\Big(-\beta \inp{p}{[f_0,f_1]}+\alpha \inp{p}{[f_0,f_2]} +\inp{p}{[f_1,f_2]}\Big).
\end{aligned}
\]
Multiplying by $r>0$ and using the notation~\eqref{eq:HighOrderH}, we get
$\alpha h_{02}-\beta h_{01}+h_{12}=0$ a.e. in $I$, as  claimed.

\medskip

\emph{Condition~\eqref{eq:COnd-d}.} Since $f_i\in C^2$, it can be seen that the functions $h_{01},h_{02},h_{12}$ are absolutely continuous along any extremal. By further deriving~\eqref{eq:COnd-c}  on $I$, we obtain
\[
\frac{d}{dt}\left(\alpha h_{02}-\beta h_{01}+h_{12}\right)=0\quad\text{a.e.\ in } I .
\]
Using~\Cref{lem:HighOrderDer} , this becomes
\[
\begin{aligned}
0&=\alpha \left (h_{002}+h_{102}u_1+h_{202}u_2\right )-\beta \left (h_{001}+h_{101}u_1+h_{201}u_2\right )+ \left (h_{012}+h_{112}u_1+h_{212}u_2\right )\\
&=(\alpha h_{002}-\beta h_{001}+h_{012})+(\alpha h_{102}-\beta h_{101}+h_{112})u_1+(\alpha h_{202}-\beta h_{201}+h_{212})u_2 ,
\end{aligned}
\]
which is~\eqref{eq:COnd-d}.

\medskip

\emph{Legendre-Clebsch condition~\eqref{eq:LegendreClebschcondition2}.}
The proof of this condition relies on the construction of
a suitable reduced single-input system that is equivalent
to the original one along the singular regime under
consideration. We describe this reduction below. 

Suppose further that $(x,u)$ is a time-optimal pair for~$\Ocp$ and that the
extremal $(x,p,u)$ is \emph{normal}. Let $J$ be a nonempty open subinterval of
$I$ on which the control $u$ takes values in the relative interior of the
one-dimensional exposed face of $U$ normal to $v$.

Let $u_a,u_b\in\partial U$ be the extreme points of the
one-dimensional exposed face of $U$ with normal vector $v$,
i.e., of
$\partial U\cap\{x\in\R^2:\langle v,x\rangle=1\}$. 
Since $u_b-u_a$ is orthogonal to $v$, upon possibly
interchanging $u_a$ and $u_b$, there exists $\lambda>0$
such that $u_b=u_a+\lambda(-\beta,\alpha)$. By~\eqref{eq:COnd-a}, the control admits the parametrization
\begin{equation}\label{eq:ControlViaUnDim}
u(t)=(1-w(t))u_a+w(t)u_b,
\end{equation}
for almost every $t\in I$, where $w\in L^\infty(I,[0,1])$
is the scalar input of the reduced system. We shall henceforth work with this scalar parametrization
of the control.

 Let $J\subseteq I$ be an open interval on which  $u(t)\in\operatorname{ri}(\llbracket u_a,u_b\rrbracket)$ almost everywhere. In terms of the scalar input $w$, this is equivalent to
requiring that $w(t)\in(0,1)$ for a.e.\ $t\in J$.
The proof now proceeds by steps.

\smallskip
\noindent\textit{Step 1: the reduced system.} Substituting~\eqref{eq:ControlViaUnDim} into $\dot x=f_0+u_1f_1+u_2f_2$ we obtain the single-input system
\begin{equation}\label{Eq:ReducedSysrem}
\dot x=g_0(x)+g_1(x)\,w,\qquad w\in[0,1],
\end{equation}
where
\begin{equation}\label{eq:DefinitionReducedOrder0}
\begin{aligned}
g_0&:=f_0+u_{a,1}f_1+u_{a,2}f_2,\\
g_1&:=(u_{b,1}-u_{a,1})f_1+(u_{b,2}-u_{a,2})f_2 .
\end{aligned}
\end{equation}
Since $u_b-u_a=\lambda(-\beta,\alpha)$, we have
\begin{equation}\label{eq:DefinitionReducedOrder}
g_1=\lambda(-\beta f_1+\alpha f_2).
\end{equation}

\smallskip
\noindent\textit{Step 2: optimality for the reduced problem.}
Suppose that $ J=(t_1,t_2)$ for certain $t_1<t_2$. By the principle of optimality
(see~\cite[Section 12.1]{Vinter2010Book}),
$(x,u)|_{[t_1,t_2]}$ is time-optimal between $x(t_1)$
and $x(t_2)$. From now on, we refer to the problem of steering the state from $x(t_1)$ to $x(t_2)$ in minimum time, subject to the dynamics~\eqref{Eq:ReducedSysrem}, as the ``\emph{reduced problem}''. Since every control $w\in(0,1)$
 induces, through
\eqref{eq:ControlViaUnDim}, an admissible control of the
original problem, it follows that $(x,w)$ is time-optimal 
for the reduced problem.
The reduced Hamiltonian is 
\[
H_{\rm red}(x,q,w)
:=\langle q,g_0(x)\rangle+w\langle q,g_1(x)\rangle=H\big(x,q,(1-w)u_a+wu_b\big).
\]
\noindent\textit{Step 3: equivalence of the adjoint state equations.}
Since the
parametrization $u=(1-w)u_a+wu_b$ is independent of $x$,
we have 
\[
\nabla_x H_{\rm red}(x,q,w)
=\nabla_x H\big(x,q,(1-w)u_a+wu_b\big).
\]
Hence, along $(x,u)$ and $(x,w)$, the adjoint equations
of the original and reduced problems coincide. Consequently, on the interval $J$, the function $p$ is a solution to the adjoint equation associated with the reduced problem.

\smallskip

\noindent\textit{Step 4: Legendre-Clebsch for the reduced system.}
The switching function of the reduced problem  computed for $q=p$
satisfies
\begin{equation}\label{eq:pg1=0}
\inp{p}{g_1}
=\lambda(\alpha h_2-\beta h_1)=0\ \mbox{ in }J,
\end{equation}
by~\eqref{eq:COnd-b}. 
Moreover, $w(t)\in(0,1)$ for almost every $t\in J$.
Thus, the  reduced extremal $(x,p,w)$ is singular with interior control,
and the Legendre-Clebsch condition for time-optimal
single-input affine systems (see~\cite[Theorem 5.2]{Kren77}
or~\cite[Theorem 2.8.3]{SLbook}) implies that there exists a further nontrivial pair $(q_0,q)$, satisfying the
maximum principle  for the reduced problem on $[t_1,t_2]$  and the conservation of the Hamiltonian with constant $q_0\ge0$, and such that\footnote{We simply note that the inequality in the cited statement
of~\cite{SLbook} is reversed with respect to ours, since that reference adopts
the minimum convention in the Pontryagin principle
(see~\cite[Theorem 2.2.1]{SLbook}), whereas we use the maximum convention
of~\Cref{lem:PMP}, as in~\cite{Kren77}.}
\begin{equation}\label{eq:LCq}
\inp{q}{[g_1,[g_0,g_1]]}\geq0
\quad\text{a.e. in }(t_1,t_2).
\end{equation}
Note that, also in this case, we necessarily have $q\neq0$, since $q=0$ would also imply $q_0=0$.

Since $w(t)\in(0,1)$,  the maximum condition for the reduced problem forces the switching function to be  $0$ on $J$, that is $\inp{q}{g_1(x)}=0$. By taking also  \eqref{eq:pg1=0} into account, 
and since $g_1(x)\neq0$ by~\eqref{assF}  and the positivity of $\lambda$,  
we have  that at a given time
$\tau\in[t_1,t_2]$, both $p(\tau)$ and $q(\tau)$ are orthogonal to the nonzero
vector $g_1(x(\tau))\in\R^2$. Since $p(\tau)\neq0$, there exists $\mu\in\R\setminus\{0\}$ 
such that $q(\tau)=\mu p(\tau)$.  By \emph{Step~3} and the linearity of the adjoint
equation, $q=\mu p$ on $J$. Since $(x,p,u)$ is by hypothesis normal,
$\inp{p}{\dot x}=\inp{p}{f_0(x)+F(x)u}=p_0>0$, and therefore
\[
q_0=\inp{q}{\dot x}=\mu\inp{p}{\dot x}=\mu p_0.
\]
Since $q_0\geq 0$, $p_0>0$ and $\mu\ne0$, this yields $\mu>0$. 
Dividing \eqref{eq:LCq} 
by $\mu$ we conclude that
\begin{equation}\label{eq:LCreduced}
\inp{p}{[g_1,[g_0,g_1]]}\geq0
\quad\text{a.e. in }J.
\end{equation}

\smallskip
\noindent\textit{Step 5: back to the original problem.}
Dividing~\eqref{eq:LCreduced} by $\lambda^2>0$ and using
\eqref{eq:DefinitionReducedOrder0}--\eqref{eq:DefinitionReducedOrder},
we obtain
\[
\big\langle p,\big(
-\beta f_1+\alpha f_2,\,
\big[f_0+u_{a,1}f_1+u_{a,2}f_2,\,
-\beta f_1+\alpha f_2\big]
\big)\big\rangle\geq0.
\]
Since $\alpha u_{a,1}+\beta u_{a,2}=1$, expanding the
Lie brackets gives
\[
\begin{aligned}
\big\langle p,\,
&\beta^2[f_1,[f_0,f_1]]
-\alpha\beta\big([f_1,[f_0,f_2]]
+[f_2,[f_0,f_1]]\big)\\
&+\alpha^2[f_2,[f_0,f_2]]
-\beta[f_1,[f_1,f_2]]
+\alpha[f_2,[f_1,f_2]]
\big\rangle\geq0.
\end{aligned}
\]
By the notation~\eqref{eq:HighOrderH}, this is precisely
\[
\alpha^2h_{202}-\alpha\beta(h_{102}+h_{201})
+\beta^2h_{101}+\alpha h_{212}-\beta h_{112}
\geq0
\quad\text{a.e. in }J,
\]
which concludes the proof.
\end{proof}

\section{Some integrable autonomous cases}\label{sec:auto_integrables}

In this section, we present some remarkable examples
in the autonomous case.
According to Assumption~\ref{Assump:BasicVectorFields}, we suppose that $f_0,f_1,f_2\in C^1(\R^2,\R^2)$. Moreover, by condition~\eqref{assF} in Assumption~\ref{Assump:BasicVectorFields} the vectors $f_1(x)$ and $f_2(x)$ are linearly independent for all $x \in \R^2$. We  can thus write
    \begin{align}\label{eq:Cb}
	[f_0, f_1](x) &= c_{11}(x) f_1(x) + c_{21}(x) f_2(x),\nonumber\\
	[f_0, f_2](x) &= c_{12}(x) f_1(x) + c_{22}(x) f_2(x),\\
	[f_1, f_2](x) &= b_1(x) f_1(x) + b_2(x) f_2(x),\nonumber
\end{align}
or, equivalently,  $ [f_0, F] = F C $ and $ [f_1, f_2] = F b $,
where $C(x) = (c_{ij}(x))_{i, j=1}^2\in \R^{2\times 2}$ and $ b(x) = (b_i(x))_{i=1}^2\in \R^2$.
With  this notation, the polar Zermelo's equation \eqref{eq:PZNEauto} takes the compact form
\begin{equation} \label{eq: theta_dot_matrix}
	\dot{\theta}^\circ = (\cos_{U^\circ} \theta^\circ,\, \sin_{U^\circ} \theta^\circ) \left( C \begin{pmatrix} -\sin_{U^\circ} \theta^\circ \\ \cos_{U^\circ} \theta^\circ \end{pmatrix} + b \right).
\end{equation}
In the remainder of this section, we work under the following hypothesis.

\begin{assumption}\label{ass:COnstancyOFTermsInZermelo}
The matrix $C$ and the vector $b$ in~\eqref{eq: theta_dot_matrix}
are constant in $\R^2$, that is, they do not depend on $x$.
\end{assumption}

\begin{remark}[Constant $C$ and $b$]\label{rem:WHENCandBareConstant}
Assumption~\ref{ass:COnstancyOFTermsInZermelo} is satisfied, in
particular, when $f_1,f_2$ are constant, linearly independent
vectors (e.g., $f_1=e_1$, $f_2=e_2$) and $f_0(x)=Ax+d$,
with $A\in\R^{2\times 2}$ and $d\in\R^2$.
In this case, $[f_1,f_2]=0$, hence $b=0$, and $[f_0,F]=-AF$,
so that $C=-F^{-1}AF$ is constant.
This corresponds to the Zermelo problem with an affine current,
governed by $\dot x=Ax+d+Fu$.
Conversely, if $f_1,f_2$ are constant, then $C$ is constant
if and only if $f_0$ is affine.
This setting is also considered in~\cite[Section 8]{DRFP2027}.
Note, however, that the vector fields $f_1,f_2$ need not be
constant for $C$ and $b$ to be constant.
Such cases are investigated further below.
\end{remark}

Under Assumption~\ref{ass:COnstancyOFTermsInZermelo}, the polar ZNE equation~\eqref{eq: theta_dot_matrix} is autonomous and depends only on the generalized angular variable $\theta^\circ$. It can therefore be integrated by the method of
separation of variables and reduced to the quadrature
\begin{equation} \label{eq: time_integral}
	t = \int \frac{d\theta^\circ}{Q (\cos_{U^\circ} \theta^\circ, \sin_{U^\circ} \theta^\circ) + b_1 \cos_{U^\circ} \theta^\circ + b_2 \sin_{U^\circ} \theta^\circ}
\end{equation}
where the homogeneous quadratic polynomial $Q:\R^2 \to \R$ has the form
$$Q(\kappa_1, \kappa_2) := (\kappa_1,\kappa_2)\, C \begin{pmatrix} -\kappa_2 \\ \kappa_1 \end{pmatrix}.$$
The values of $\theta^\circ$ at which the denominator
in~\eqref{eq: time_integral} vanishes are equilibrium points
of the polar Zermelo equation~\eqref{eq: theta_dot_matrix}.
Away from these equilibria, $t$ and $\theta^\circ$ are thus
related by the quadrature~\eqref{eq: time_integral}.

Let us now analyze equation~\eqref{eq: time_integral} outside  singular regimes 
for three particular cases in which Assumption~\ref{ass:COnstancyOFTermsInZermelo} holds true.

\begin{example}[Vortex drift]
\label{example of vortex flow}
If $f_1$ and $f_2$ are constant and $f_0$ is linear, then $C$ and $b$ are constant (Remark~\ref{rem:WHENCandBareConstant}), and in particular $b=0$. Let us analyze in detail the case of a ``vortex'' drift and a constant wind, i.e.,
$$f_0 = \begin{pmatrix} -x_2 \\ x_1 \end{pmatrix},\quad f_1 = \begin{pmatrix} 1 \\ 0 \end{pmatrix},\quad f_2 = \begin{pmatrix} 0 \\ 1 \end{pmatrix},$$
so that $F=\operatorname{Id}_2$, and then
$$C = \begin{pmatrix} 0 & 1 \\ -1 & 0 \end{pmatrix}, \quad b = \begin{pmatrix} 0 \\ 0 \end{pmatrix}.$$
The polar ZNE~\eqref{eq:PZNEauto} becomes
\begin{equation}\label{eq:PZNE_integ_cases}
\dot\theta^\circ=\cos_{U^\circ}^2\theta^\circ+\sin^2_{U^\circ}\theta^\circ.
\end{equation}
By \eqref{eq:change_coord} and Remark~\ref{rem:PMPconsequences}, the right-hand side equals $\tfrac{\|h\|^2}{r^2}>0$. Hence $\theta^\circ$ is strictly increasing, there are no equilibria, and singular regimes are excluded by \Cref{cor:sing}. The quadrature~\eqref{eq: time_integral} reads
\begin{equation} \label{eq: time_integral_circle}
	t = \int \frac{d\theta^\circ}{\cos_{U^\circ}^2 \theta^\circ + \sin_{U^\circ}^2 \theta^\circ}.
\end{equation}
Note that if $U$ is not a closed disk centered at $0$, the denominator is not constant. Let us analyze the quadrature completely for an ellipse $U = \{u\in\R^2\,:\, \frac{u_1^2}{a_1^2} + \frac{u_2^2}{a_2^2} \leqslant 1 \}$, with $a_1\ge a_2>0$ without loss of generality.     The elliptic parametrization of the boundary is $u_1(\varphi)=a_1\cos \varphi$, $u_2(\varphi)=a_2\sin \varphi$, while the heading angle $\alpha$ (putting north along the positive $x$-axis) is given by 
      \begin{equation}\label{eq:head}
    \alpha=\begin{cases}
    -\frac{\pi}{2}&\mbox{if }\varphi=-\frac{\pi}{2},\\
    \arctan(\frac{a_2}{a_1}\tan \varphi)&\mbox{if }\varphi\in(-\frac{\pi}{2},\frac{\pi}{2}),\\
    \frac{\pi}{2}&\mbox{if }\varphi=\frac{\pi}{2},\\
    \pi+\arctan(\frac{a_2}{a_1}\tan \varphi)&\mbox{if }\varphi\in(\frac{\pi}{2},\frac{3\pi}{2}).    
    \end{cases}
    \end{equation}
     According to the definition of the angle $\theta$ (see also \cite[Example 2]{Lokut2019}) we have $\theta=a_1 a_2 \varphi$ and, hence, 
	$$\begin{cases} \cos_U \theta = a_1 \cos \frac{\theta}{a_1 a_2} \\ \sin_U \theta = a_2 \sin \frac{\theta}{a_1 a_2}. \end{cases}$$
	Moreover $U^\circ$ is again an ellipse, given here below together with its generalized trigonometrical parametrization and the expression for the correspondence $\theta\leftrightarrow \theta^\circ$, which, in this case is a $1$-to-$1$ function: 
	\begin{equation}\label{eq:rel0}
    U^\circ = \{\nu\in\R^2\, :\,   a_1^2 \nu_1^2 + a_2^2 \nu_2^2 \leqslant 1\},
\qquad
	\begin{cases} \cos_{U^\circ} \theta^\circ = \frac{1}{a_1} \cos (a_1 a_2 \theta^\circ) \\ \sin_{U^\circ} \theta^\circ = \frac{1}{a_2} \sin (a_1 a_2 \theta^\circ) \end{cases}\quad\text{and}\quad \theta^\circ = \frac{\theta}{a_1^2 a_2^2}.
    \end{equation}
According to the expression of $\theta$, we have thus $\varphi=a_1a_2\theta^\circ$ and, as $\theta^\circ$ is known, the heading angle $\alpha$ can be computed by using~\eqref{eq:head}.
Therefore,~\eqref{eq: time_integral_circle} takes the form
\[
t =\int \frac{d\varphi}{\frac{a_2}{a_1} \cos^2 \varphi + \frac{a_1}{a_2} \sin^2 \varphi}
= t_0+\arctan\Big(\frac{a_1}{a_2}\tan\varphi\Big),
\]
where $t_0\in\R$  is an integration constant and $\arctan(\frac{a_1}{a_2}\tan\varphi)$ is understood as a
continuous, strictly increasing determination of this
expression as a function of $\varphi$.   Setting $\tau:=t-t_0$, we get
\[
\varphi(t)=\arctan\Big(\frac{a_2}{a_1}\tan \tau\Big),
\qquad
\cos\varphi=\frac{a_1\cos\tau}{\sqrt{a_1^2 \cos^2 \tau + a_2^2 \sin^2 \tau}},
\quad
\sin\varphi=\frac{a_2\sin\tau}{\sqrt{a_1^2 \cos^2 \tau + a_2^2 \sin^2 \tau}},
\]
and the state equation $\dot x=f_0(x)+(a_1\cos\varphi,\,a_2\sin\varphi)^\top$ takes the form
\[
\dot x=\begin{pmatrix}0&-1\\1&0\end{pmatrix}x+\frac{1}{\sqrt{a_1^2 \cos^2 \tau + a_2^2 \sin^2 \tau}}\begin{pmatrix} a_1^2 \cos \tau\\ a_2^2 \sin \tau\end{pmatrix}.
\]
The rotation matrix $R(\tau) := \left(\begin{smallmatrix} \cos \tau & -\sin \tau \\ \sin \tau & \cos \tau \end{smallmatrix}\right)$ is a fundamental matrix of the associated homogeneous system, so by the variation-of-constants formula
\[
x(t)=R(\tau)\bigg[\begin{pmatrix}k_1\\k_2\end{pmatrix}+\int_0^{\tau} \frac{1}{\sqrt{a_1^2 \cos^2 s + a_2^2 \sin^2 s}} \begin{pmatrix} a_1^2 \cos^2 s + a_2^2 \sin^2 s \\ (a_2^2-a_1^2)\cos s\sin s \end{pmatrix} ds\bigg],
\]
with $k=(k_1,k_2)\in\R^2$ an integration constant. The first component of the integrand is $\sqrt{a_1^2 \cos^2 s + a_2^2 \sin^2 s}$, while the second is precisely the derivative of this expression with respect
to $s$. Absorbing the resulting constant $-a_1$ into $k_2$ (that is, setting $c_1:=k_1$ and $c_2:=k_2-a_1$), we obtain 
\begin{equation}\label{eq:trajectory_vortex}
\begin{pmatrix} x_1(t) \\ x_2(t) \end{pmatrix} = \begin{pmatrix} \cos \tau & -\sin \tau \\ \sin \tau & \cos \tau \end{pmatrix} \begin{pmatrix} c_1 + a_1 E\!\left(\tau, 1 - \frac{a_2^2}{a_1^2}\right) \\[4pt] c_2 + \sqrt{a_1^2 \cos^2 \tau + a_2^2 \sin^2 \tau} \end{pmatrix},\qquad \tau=t-t_0,
\end{equation}
where $t_0,c_1,c_2\in\R$ are integration constants and $E(\varphi, m)$ is the incomplete elliptic integral of the second kind with parameter $m$. In the particular case of a circle, i.e., when
$a_1=a_2=a$, we have $E(\tau,0)=\tau$, and the above
expression simplifies to
\[
\begin{pmatrix} x_1(t) \\ x_2(t) \end{pmatrix} = \begin{pmatrix} \cos \tau & -\sin \tau \\ \sin \tau & \cos \tau \end{pmatrix} \begin{pmatrix} c_1+a\tau \\ c_2+a \end{pmatrix},
\]
where the constant $a$ in the second component can be absorbed into $c_2$.
\end{example}

	\begin{example}
In \Cref{example of vortex flow}, a major role is played by the fact that $[f_1,f_2]=0$, that is, $b=0$. Let us now analyze an example where $[f_1,f_2]\neq 0$, with
$$f_0 = \begin{pmatrix} 1 \\ 0 \end{pmatrix},\quad f_1 = \begin{pmatrix} e^{-x_2} \\ 0 \end{pmatrix},\quad f_2 = \begin{pmatrix} 0 \\ 1 \end{pmatrix}.$$
The drift $f_0$ is constant and equal to $1$ along the horizontal direction, and the horizontal wind strengthens in the $-x_2$ direction. Depending on the coordinate $x_2$, we have the following properties:
\begin{itemize}[leftmargin=*]
	\item if $x_2>0$ is sufficiently large, the system is \emph{not} locally controllable\footnote{
    A system is \emph{locally controllable}
at $x_0$ if, for every neighborhood $X_1$ of $x_0$,
there exists a neighborhood $X_2$ of $x_0$ such that
every state in $X_2$ can be reached from $x_0$
without leaving $X_1$.}. Indeed, the horizontal component of the transformed velocity set $FU$ becomes arbitrarily small  as $x_2$ increases, and the control cannot compensate (locally) the drift~$f_0$. In other words, for $x\in \R^2$ with $x_2\gg0$ we have $0\notin\interior(f_0+U_{F(x)})$.
	\item if $x_2<0$ is sufficiently large (in absolute value), the system is locally controllable.
\end{itemize}
The Lie brackets of the vector fields are
$$[f_0, f_1] = 0,\quad [f_0, f_2] = 0,\quad [f_1, f_2] = f_1,$$
so that, with the notation introduced at the beginning of the section (see \eqref{eq:Cb}), we have  $C = 0$ and $b = (1,0)$. Hence the quadrature~\eqref{eq: time_integral} takes the form
\begin{equation}
\label{eq: quadrature in a nontrivial example}
t = \int \frac{d\theta^\circ}{\cos_{U^\circ} \theta^\circ},
\end{equation}
and the equilibria of the polar Zermelo's equation~\eqref{eq: theta_dot_matrix} are those $\theta^\circ$ with $\cos_{U^\circ}\theta^\circ=0$.

Let us now consider the motion away from these equilibria. On any interval on which $\cos_{U^\circ}\theta^\circ(t)\neq 0$, the function $\theta^\circ(t)$ is strictly monotone, so we can use $\theta^\circ$ as the independent variable, with $dt=d\theta^\circ/\cos_{U^\circ}\theta^\circ$. Using the relation
\[
\frac{d}{d\theta^\circ}\cos_{U^\circ}\theta^\circ=-\sin_U\theta,
\]
see~\cite[Section 2]{Lokut2019}, the second component of the state equation gives
\[
dx_2=\sin_U\theta\,dt=\sin_U\theta\,\frac{d\theta^\circ}{\cos_{U^\circ}\theta^\circ}
=-\frac{d\cos_{U^\circ}\theta^\circ}{\cos_{U^\circ}\theta^\circ}
=-d\ln|\cos_{U^\circ}\theta^\circ|.
\]
Integrating, we find
\begin{equation}\label{eq:x2_theta_example}
x_2(t)=c_2-\ln|\cos_{U^\circ}\theta^\circ(t)|,
\end{equation}
where $c_2\in\R$ is an integration constant. In particular, $e^{-x_2(t)}=e^{-c_2}|\cos_{U^\circ}\theta^\circ(t)|$. Since $\cos_{U^\circ}\theta^\circ(t)$ does not vanish on the considered interval, its sign
$\sigma:=\operatorname{sgn}(\cos_{U^\circ}\theta^\circ(t))\in\{-1,1\}$ is constant there. For the first component we obtain
\[
dx_1=\big(1+e^{-x_2}\cos_U\theta\big)\,dt
=dt+e^{-c_2}\,\frac{|\cos_{U^\circ}\theta^\circ|}{\cos_{U^\circ}\theta^\circ}\,\cos_U\theta\,d\theta^\circ
=dt+\sigma e^{-c_2}\cos_U\theta\,d\theta^\circ .
\]
Recalling also that
\[
\frac{d}{d\theta^\circ}\sin_{U^\circ}\theta^\circ=\cos_U\theta,
\]
this reads $dx_1=dt+\sigma e^{-c_2}\,d\sin_{U^\circ}\theta^\circ$, and integrating we get
$x_1(t)=c_1+t+\sigma e^{-c_2}\sin_{U^\circ}\theta^\circ(t)$, where $c_1\in\R$ is another integration constant.

In conclusion, outside the equilibria of the  polar ZNE, the state trajectory is given by
\begin{equation}\label{eq:trajectory_nontrivial_example}
\begin{cases}
x_1(t)=c_1+t+\sigma e^{-c_2}\sin_{U^\circ}\theta^\circ(t),\\[4pt]
x_2(t)=c_2-\ln\!\big(\sigma\cos_{U^\circ}\theta^\circ(t)\big),
\end{cases}
\end{equation}
where $t$ and $\theta^\circ(t)$ are related through the quadrature~\eqref{eq: quadrature in a nontrivial example}, and $\sigma\in\{-1,1\}$ is constant along each such trajectory. 
Note that no specific choice of $U$ has been made so far.
Once $U$ and its polar $U^\circ$ are specified and explicit
expressions for the generalized trigonometric functions
$\cos_{U^\circ}$ and $\sin_{U^\circ}$ are available,
the solution is given by~\eqref{eq:trajectory_nontrivial_example},
with $\theta^\circ(t)$ determined by the
quadrature~\eqref{eq: quadrature in a nontrivial example}.
\end{example}

\begin{example}
Let us consider the minimum time problem under a linear current
\begin{equation}
    \label{eq:EllipsesControlLinearCurrent}
    \begin{cases}
    \dot x_1(t)=u_1(t)-\eps x_1(t)\\
    \dot x_2(t)=u_2(t)\\
    x_1(0)=x_2(0)=0.
    \end{cases}
\end{equation}
This corresponds to choosing $f_0(x)=(-\eps x_1,0)^\top$, $f_1(x)=(1,0)^\top$, $f_2(x)=(0,1)^\top$, hence $F=\operatorname{Id}_2$. By a direct computation we have
\[
[f_0,f_1]=\begin{pmatrix}\eps\\0\end{pmatrix},\qquad
[f_0,f_2]=\begin{pmatrix}0\\0\end{pmatrix},\qquad
[f_1,f_2]=0,
\]
so that $C=\begin{pmatrix}\eps&0\\0&0\end{pmatrix}$ and $b=0$ are constant (see Remark~\ref{rem:WHENCandBareConstant}), and the polar Zermelo  equation~\eqref{eq: theta_dot_matrix} becomes
\begin{equation}\label{eq:PZNE_linear_current}
\dot{\theta}^\circ=-\eps\cos_{U^\circ}\theta^\circ\,\sin_{U^\circ}\theta^\circ .
\end{equation}
Its equilibria are the values of $\theta^\circ$ with $\cos_{U^\circ}\theta^\circ\sin_{U^\circ}\theta^\circ=0$. Outside them, the quadrature~\eqref{eq: time_integral} (with $Q(\kappa_1,\kappa_2)=-\eps \kappa_1\kappa_2$  and $b=0$) reads
\begin{equation}\label{eq:quadrature_linear_current}
-\eps t=\int\frac{d\theta^\circ}{\cos_{U^\circ}\theta^\circ\,\sin_{U^\circ}\theta^\circ}.
\end{equation}
 Note that so far no assumption on $U$ has been made.

Let us now suppose to have again an elliptic control set $U=\{u\in\R^2\ :\ \frac{u_1^2}{a_1^2}+\frac{u_2^2}{a_2^2}\le1\}$, as in~\Cref{example of vortex flow}. Using~\eqref{eq:rel0} and the relation $\varphi=a_1a_2\theta^\circ$, where $\varphi$ is the angle of the elliptic parametrization of $\partial U$, we have
\[
\cos_{U^\circ}\theta^\circ\sin_{U^\circ}\theta^\circ=\frac{1}{a_1a_2}\cos\varphi\sin\varphi,
\qquad d\theta^\circ=\frac{d\varphi}{a_1a_2},
\]
so that~\eqref{eq:PZNE_linear_current} becomes
\[
\dot\varphi=-\eps\cos\varphi\sin\varphi
\]
and the quadrature~\eqref{eq:quadrature_linear_current} reduces to
\[
-\eps t=\int\frac{d\varphi}{\sin\varphi\cos\varphi}=\ln|\tan\varphi|+c_0,
\]
where $c_0$ is a constant of integration.
Setting $c:=\pm e^{-c_0}\neq0$, we obtain the family of solutions
\[
\varphi(t)=\arctan\!\big(c\,e^{-\eps t}\big)+k\pi,\qquad c\in\R,\ k\in\Z,
\]
where $c=0$ corresponds to the equilibria $\varphi\in\pi\Z$ (the equilibria $\varphi\in\frac{\pi}{2}+\pi\Z$ are recovered in the limit $c\to\pm\infty$). From the latter, we can compute the two components of the control
\[
\begin{cases}
u_1(t)=a_1\cos\varphi(t),\\
u_2(t)=a_2\sin\varphi(t).
\end{cases}
\]
This has been explicitly done in \cite[Example 8.6]{DRFP2027}. With respect to the latter computation, which is based on the standard ZNE, the advantage of using the polar ZNE is that it does not require distinguishing between normal and abnormal cases, thereby simplifying the computations.
\end{example}

\section{Conclusions}

In this paper we have derived a polar form of  Zermelo's navigation equation for a class of planar minimum-time problems with a convex control set $U$. The equation is obtained by parameterizing the boundaries of $U$ and of its polar set $U^\circ$ through convex trigonometry. Compared with previous navigation equations, it requires no regularity of $\partial U$, allows for fairly general drift and control vector fields, and holds on the whole time horizon without distinguishing between regular and singular regimes. Moreover, the analysis also provided necessary conditions for singular regimes  and, in the autonomous case, higher-order conditions, including a Legendre-Clebsch-type inequality.

The sailing-inspired setting, with $F$ taking values in the cone generated by $SO(2)$, shows how these tools work in practice. For a persistently rotating wind, the monotonicity of $\theta^\circ$ rules out singular regimes, and, when the rotation is not too fast, the optimal strategy is bang-bang with a single tack, in agreement with standard regatta tactics. Independently of sailing, in some autonomous cases (e.g., commuting control fields and linear drift) the polar ZNE  reduces to a quadrature equation and can be integrated explicitly, further showing its applicability.

\appendix

\section{Miscellanea on planar  convex duality}\label{app:convex_analysis}

In this appendix, we collect some definitions and properties from convex analysis that are used throughout the article. The only proof included here concerns the correspondence between one-dimensional exposed faces of a convex body and exposed points of its polar set.

Let $K$ be a compact convex subset of $\R^2$ with $0\in\interior(K)$.
For our purposes, it is convenient to formulate some
classical notions of convex geometry
(see, e.g., \cite[Chapter 1]{Schneider1993})
in terms of the support function
$\sigma_K(k^*):=\sup_{k\in K}\langle k^*,k\rangle$
of $K$ and its subdifferential
$\partial\sigma_K(k^*)=
\argmax_{k\in K}\langle k^*,k\rangle$.

The {\em polar set} of $K$ is classically defined by $$K^\circ:=
\{k^*\in \R^2\,\colon\,\langle k^*,k\rangle\leq 1\ \forall k\in K\}$$
and, in terms of the support function, it can be written as 
$$K^\circ=\{
k^*\in \R^2\,\colon\,\sigma_K(k^*)\leq 1\},
$$ 
while the boundary admits the following characterization (see \cite[Theorem 1.7.6]{Schneider1993} and \cite[2.36 Theorem(e)]{Clarke2013}):
\begin{equation}
\label{Eq: Polar Set Boundary}
\partial K^\circ
=\{k^*\in\mathbb R^2:\sigma_K(k^*)=1\}.
\end{equation}
In view of our assumptions on \(K\), the polar set $K^\circ$ is compact, convex with $0$ in the interior. Moreover, by the Bipolar Theorem, we have $K^{\circ\circ}=K$ (see \cite[Theorem 1.6.1]{Schneider1993}).

The subdifferential of the support function provides a natural way to describe exposed faces and exposed points. Indeed, a nonempty subset $E\subseteq K$ is called an 
\emph{exposed face} of $K$ if there exists 
$k^*\in\mathbb R^2\setminus\{0\}$ such that
\[
E=\partial\sigma_K(k^*).
\]
In this case, $k^*$ is said to \emph{expose} $E$.
In particular, a point $k\in K$ is called an
\emph{exposed point} of $K$ if
\[
\partial\sigma_K(k^*)=\{k\}
\]
for some $k^*\neq 0$. 
   Note that the exposed points are extreme points, but not viceversa. 

As shown by the following lemma, there is a natural duality between one-dimensional exposed faces of $K$ and certain exposed points of $K^\circ$. Since any exposed face of affine dimension one is a closed line segment contained in $\partial K$, we shall denote it by $\llbracket k_1,k_2\rrbracket$ and its relative interior by $(k_1,k_2)$,
where $k_1$ and $k_2$ are its endpoints.

\begin{lemma}\label{lem:isolated_extreme}
Let
$\overline S=\llbracket k_1,k_2\rrbracket$
be an exposed one-dimensional face of $K$.
Then, for every $k_0\in(k_1,k_2)$ the set
$N_K(k_0)\cap\partial K^\circ$ consists of a single point
$p_S$, and 
\[
\partial\sigma_{K^\circ}(k_0)=\{p_S\},
\qquad
\partial\sigma_K(p_S)=\overline S.
\]
In particular, $p_S$ is an exposed point of $K^\circ$.
\end{lemma}

\begin{proof}
Fix $k_0\in (k_1,k_2)$. Since $\overline S$ is a
one-dimensional exposed face of $K$, by definition there exists
$n\in\R^2\setminus\{0\}$ such that
$\partial\sigma_K(n)=\overline S$.
Since $k_0$ lies in the relative interior of $\overline S$,
the normal cone to $K$ at $k_0$ is given by the ray
\[
N_K(k_0)=\{\lambda n:\lambda\geq 0\}.
\]
Since $0\in\operatorname{int}K$, we have
$\sigma_K(n)>0$. By positive homogeneity of $\sigma_K$ and the characterization \eqref{Eq: Polar Set Boundary}, we obtain
\[
N_K(k_0)\cap\partial K^\circ
=\{p_S\},\mbox{ with }p_S=\frac{n}{\sigma_K(n)}.
\]
Combining~\eqref{Eq: Polar Set Boundary} with the identity
$K=K^{\circ\circ}$ (see~\cite[Theorem 1.6.1]{Schneider1993}),
we obtain
\(
\partial K=\{k\in\mathbb R^2:\sigma_{K^\circ}(k)=1\}.
\)
Thus, $k_0\in\partial K$ implies that
$\sigma_{K^\circ}(k_0)=1$. 
Hence
\[
\begin{aligned}
\partial\sigma_{K^\circ}(k_0)
&=\{p\in K^\circ:\langle p,k_0\rangle=1\}\\
&=\{p\in \R^2:\sigma_K(p)\le1\mbox{ and } \langle p,k_0\rangle=1\}\\
&=\{p\in \R^2:\sigma_K(p)=1\mbox{ and } \langle p,k_0\rangle=\sigma_K(p)\}\\
&=\partial K^\circ\cap N_K(k_0)=\{p_S\},
\end{aligned}
\]
where, in the last but one equality, we used the characterization $N_K(k_0)=\{p\in\R^2\colon \langle p,k_0\rangle=\sigma_K(p)\}$ (see \cite[Proposition III.5.3.3]{HiriartUrruty1993ConvexAnalysis}).
Thus $p_S$ is an exposed point of $K^\circ$.
Finally, since $p_S$ is a positive multiple of $n$
and $n$ exposes $\overline S$, we also have
$\partial\sigma_K(p_S)=\overline S$, which concludes the proof.
\end{proof}

\begin{remark}
The previous lemma provides a correspondence $S\leftrightarrow p_S$ between  
the flat portions of $\partial K$ and exposed points
of the polar body $K^\circ$.
 This correspondence is illustrated in a particular case in~\Cref{fig:sail_1segment}.
\end{remark}

\noindent
{\bf Acknowledgements.}  
M.D.R., L.F.\ and M.P.\ are members of GNAMPA--INdAM. The present work was supported by the European Social Fund Plus (ESF+) – Regional Programme 2021-2027 of the Autonomous Region Friuli Venezia Giulia [Specific Program 22/23, Linea A - PhD Scholarship]. CUP: G23C23001130008

\bibliographystyle{abbrv}

\bibliography{freddi}

\end{document}